\documentclass[11pt]{amsart}

\usepackage[letterpaper,margin=1in]{geometry}
\usepackage{graphicx}
\usepackage{amssymb}
\usepackage{amsmath}
\usepackage{xcolor}
\usepackage{tikz}
\usepackage[final,expansion=false]{microtype}
\usepackage[colorlinks=true,linkcolor=blue!45!black,citecolor=blue!45!black,urlcolor=blue!45!black]{hyperref}

\numberwithin{equation}{section}

\theoremstyle{plain}
\newtheorem{thm}{Theorem}[section]
\newtheorem{prop}[thm]{Proposition}
\newtheorem{cor}[thm]{Corollary}
\newtheorem{lem}[thm]{Lemma}
\newtheorem{namedthm}{Theorem}

\theoremstyle{definition}
\newtheorem{definition}[thm]{Definition}
\newtheorem{rem}[thm]{Remark}

\makeatletter
\@namedef{subjclassname@2020}{\textup{2020} Mathematics Subject Classification}
\makeatother

\newcommand{\Teich}{\mathcal{T}}
\newcommand{\MCG}{\mathrm{MCG}}
\newcommand{\PSL}{\mathrm{PSL}_2(\mathbb{R})}
\newcommand{\SL}{\mathrm{SL}_2(\mathbb{R})}
\newcommand{\HH}{\mathbb{H}^2}
\newcommand{\tr}{\operatorname{tr}}
\newcommand{\im}{\operatorname{Im}}
\newcommand{\arccosh}{\operatorname{arccosh}}

\newcommand{\statementB}[1]{%
Let $k>c$, and let $\zeta_{k,1},\dots,\zeta_{k,N(k)}$ be the curves of #1 with exactly $k$ self-intersections, numbered as above.
\begin{enumerate}
\item $m_{\zeta_{k,1}}=2\log k+O(1)$ as $k\to\infty$;
\item $m_{\zeta_{k,N(k)}}=m_{\gamma_0}\sqrt{k/c}+O(\log k)$ as $k\to\infty$;
\item the inf invariants of $\zeta_{k,1},\dots,\zeta_{k,N(k)-1}$ are pairwise distinct, and $N(k)-1>\sqrt{k/c}-5/2$.
\end{enumerate}}

\newcommand{\statementC}{%
Suppose that $\Sigma$ has at least one puncture. There is a constant $C$, which only depends on $\Sigma$, such that for every $L\geq0$ the interval $[L,L+Ce^{-L/2}]$ contains the inf invariant of a filling closed curve on $\Sigma$.}

\title[Inf invariants on punctured surfaces]{Inf invariants of filling curves on punctured surfaces}

\author{Sayantika Mondal}
\address[Sayantika Mondal]{Department of Mathematics, Fordham University, Bronx, NY 10458}
\email{smondal6@fordham.edu}


\begin{document}

\begin{abstract}
The inf invariant of a filling closed curve on a surface of finite type is the minimum of its hyperbolic length over Teichm\"uller space, and its designer metric is the point where this minimum is attained. On a surface with at least one puncture, starting from a primitive filling curve with $c$ self-intersections, we construct a two-parameter family of filling curves, using a puncture. We give an exact formula for their hyperbolic lengths at every point of Teichm\"uller space. From it we obtain their inf invariants up to a bounded error, and we show that their designer metrics stay in a compact set and converge as either parameter goes to infinity. We also compute their self-intersection numbers. It follows that, for every $k>c$, more than $\sqrt{k/c}-5/2$ of these curves have exactly $k$ self-intersections and pairwise distinct inf invariants. Finally, we bound the gaps between their inf invariants, and we deduce that the gaps in the inf spectrum of the surface tend to zero: for every $L\geq0$, the interval $[L,L+Ce^{-L/2}]$ contains the inf invariant of a filling curve, where $C$ only depends on the surface.
\end{abstract}

\maketitle

\section{Introduction}\label{sec:intro}

Let $\Sigma$ be an orientable surface of finite type with negative Euler characteristic, and let $\Teich(\Sigma)$ be its Teichm\"uller space. Every essential closed curve $\gamma$ on $\Sigma$ has a hyperbolic length function $\ell_\gamma:\Teich(\Sigma)\to\mathbb{R}$, which gives the length of the closed geodesic in its homotopy class for each hyperbolic metric. In the rest of the paper, length always means hyperbolic length. Following~\cite{basmajian2025}, we call
\[
m_\gamma:=\inf_{X\in\Teich(\Sigma)}\ell_\gamma(X)
\]
the \emph{inf invariant} of $\gamma$. When $\gamma$ is filling, $\ell_\gamma$ attains its minimum $m_\gamma$ at a unique point $X_\gamma$ (Lemma~\ref{lem:optimal}; see~\cite[Lemma~3.1]{basmajian2025} for closed surfaces), which is called the \emph{designer metric} of $\gamma$. The inf invariant only depends on the mapping class group orbit of $\gamma$. So two curves with different inf invariants are of different types, even if they have the same self-intersection number.

For closed surfaces, in joint work with Basmajian~\cite{basmajian2025}, we constructed infinitely many pairs of filling curves with the same self-intersection number and different inf invariants, and asked how many types of curves with $k$ self-intersections the inf invariant distinguishes~\cite[Question~3]{basmajian2025}. In this paper $\Sigma$ has at least one puncture. To study this question, we construct a two-parameter family of filling curves. This family is different from the one in~\cite{basmajian2025}: its construction uses a puncture of $\Sigma$, and the proofs rely on the geometry of the cusp.
The results of this paper are part of my PhD thesis~\cite{mondal2026thesis}.

\begin{namedthm}[Theorem~\ref{thm:inf} and Proposition~\ref{prop:selfint}]\label{thmA}
Suppose that $\Sigma$ has at least one puncture. Let $\gamma_0$ be a primitive filling closed curve on $\Sigma$, with $c$ self-intersections, and let $m_{\gamma_0}$ and $X_{\gamma_0}$ be its inf invariant and its designer metric. There is a family of primitive filling closed curves $\gamma_{m,n}$ on $\Sigma$, $m,n\geq1$, such that $\gamma_{m,n}$ has exactly $cn^2+n-1+m$ self-intersections, with the following properties.
\begin{enumerate}
\item For all $m,n\geq1$,
\[
m_{\gamma_{m,n}}=n\,m_{\gamma_0}+2\log m+O(1),
\]
where the $O(1)$ depends neither on $m$ nor on $n$.
\item The designer metrics $X_{\gamma_{m,n}}$, $m,n\geq1$, lie in a compact subset of $\Teich(\Sigma)$. They converge to $X_{\gamma_0}$ as $n\to\infty$, uniformly in $m$, and for every fixed $n$ they converge as $m\to\infty$ to a point of $\Teich(\Sigma)$ which only depends on $\gamma_0$, on $n$, and on the loop $\eta$ around the puncture used in the construction.
\end{enumerate}
\end{namedthm}

The curves $\gamma_{m,n}$ are constructed in Section~\ref{subsec:base}. Item~(2) is in contrast with~\cite{basmajian2025}, where the designer metrics of curves which wind many times around a simple closed curve degenerate by pinching this curve~\cite[Lemma~4.3 and Theorem~5.1]{basmajian2025}.

The main ingredient in the proof of Theorem~\ref{thmA}, and in the rest of the paper, is a formula for the length of $\gamma_{m,n}$ at every point of $\Teich(\Sigma)$ (Proposition~\ref{prop:length}).

\subsection*{Curves with the same self-intersection number}
By Theorem~\ref{thmA}, for $k>c$, the curves of the family with exactly $k$ self-intersections are
\[
\zeta_{k,n}:=\gamma_{k-cn^2-n+1,\,n},\qquad1\leq n\leq N(k),
\]
where $N(k)$ is the largest integer $n$ with $cn^2+n-1<k$.

\begin{namedthm}[Theorem~\ref{thm:level}]\label{thmB}
\statementB{the family of Theorem~\ref{thmA}}
\end{namedthm}

The orders $\log k$ and $\sqrt k$ are the smallest and the largest possible: a closed geodesic with $k$ self-intersections on a hyperbolic surface has length at least of order $\log k$~\cite{basmajian2013universal}, and every closed curve with $k$ self-intersections has length at most $4\sqrt{2|\chi(\Sigma)|k}$ for some metric~\cite[Theorem~1.2]{aougab2018counting}. If $\gamma_0$ has the smallest number of self-intersections among the filling curves on $\Sigma$, item~(3) gives a lower bound of order $\sqrt k$, depending only on $\Sigma$, for the number of types of filling curves with $k$ self-intersections which are distinguished by their inf invariants (Corollary~\ref{cor:count}). This is a partial answer to~\cite[Question~3]{basmajian2025}.

\subsection*{Gaps in the inf spectrum}
The \emph{inf spectrum} of a surface is the set of the inf invariants of the types of its essential closed curves, counted with multiplicity~\cite{basmajian2026inf}. For closed surfaces it is studied in~\cite{basmajian2025,basmajian2026inf}; in particular the number of types of closed curves with inf invariant at most $L$ grows exponentially in $L$~\cite[Theorem~1.1]{basmajian2026inf}. Our next result is of a different kind: it bounds the gaps in the inf spectrum.

\begin{namedthm}[Theorem~\ref{thm:gaps}]\label{thmC}
\statementC
\end{namedthm}

So, if $0\leq a<b$ and no closed curve on $\Sigma$ has its inf invariant in the interval $(a,b)$, then $b-a\leq Ce^{-a/2}$. The gaps in the inf spectrum of $\Sigma$ tend to zero, at least exponentially fast. This holds for the whole inf spectrum of $\Sigma$: the curves of Theorem~\ref{thmA} are only the tool for the proof. The exponent $1/2$ cannot be improved in general: on the thrice-punctured sphere, the gap which follows each value $a$ of the inf spectrum is larger than $2e^{-a/2}$ (Remark~\ref{rem:pants}).

In the proof, we bound the gaps between the inf invariants of the curves of Theorem~\ref{thmA}: the inf invariants of $\gamma_{m,n}$ and $\gamma_{m+1,n}$ differ by about $2/m$ (Proposition~\ref{prop:mstep}), and by an amount between two constant multiples of $e^{-(m_{\gamma_{m,n}}-n\,m_{\gamma_0})/2}$ (Proposition~\ref{prop:gapL}).

\subsection*{Related results}
The relation between self-intersection number and length has been studied on a fixed hyperbolic surface, over the Teichm\"uller space of a fixed surface, and over all surfaces; see for instance~\cite{basmajian1993stable,basmajian2013universal,chas2010punctured,chas2012doubly,erlandsson2020short,sapir2016bounds,shen2022minimal,tan1996self,torkaman2024intersection,vo2022short}. Geodesics which wind into cusps appear in~\cite{erlandsson2020short,torkaman2024intersection,vo2022short}. Infima of length functions were studied by Gaster~\cite{gaster2017infima}, by Aougab, Gaster, Patel and Sapir~\cite{aougab2017building}, and, for geodesic currents, by Hensel and Sapir~\cite{hensel2023projection}. The lengths of specific filling curves are computed or estimated in~\cite{arettines2015geometry,girondo2023minima,wang2024length,zhang2008hyperbolic}. The number of types of closed curves with at most $k$ self-intersections grows at least exponentially in $\sqrt k$~\cite[Theorem~1.1]{sapir2016orbits}; see~\cite{aougab2018counting} for sharper bounds on closed surfaces, and~\cite{cahn2018mapping} when $k$ is fixed and the surface grows. The length formula involves a logarithmic version of Penner's $\lambda$-lengths~\cite{penner1987decorated}, and it is a computation in the spirit of trace coordinates on Teichm\"uller spaces~\cite{goldman2009trace}.

\subsection*{Organization}
Section~\ref{sec:background} recalls background. Section~\ref{sec:family} defines the family and proves the length formula. Section~\ref{sec:inf} proves the statements of Theorem~\ref{thmA} on inf invariants and designer metrics, and Section~\ref{sec:selfint} shows that the curves $\gamma_{m,n}$ are primitive and computes their self-intersection numbers. Sections~\ref{sec:level} and~\ref{sec:gaps} prove Theorems~\ref{thmB} and~\ref{thmC}.

\subsection*{Acknowledgements}
The author thanks Ara Basmajian for many helpful discussions. Part of this work is contained in the author's PhD thesis~\cite{mondal2026thesis}.

\subsection*{Use of AI}
Most of the research for this paper was done before the use of AI tools in mathematics was commonplace. In more recent edits and finalizing of this draft AI tools (Claude) were used to improve the proofs, particularly some of the constants, and the exposition.

\section{Background}\label{sec:background}

Throughout, $\Sigma$ is an orientable surface of finite type with negative Euler characteristic and at least one puncture, with a fixed orientation, and $\MCG(\Sigma)$ is its mapping class group~\cite{farb2012primer}. We follow the conventions of~\cite[Section~2]{basmajian2025}; see~\cite{mondal2026thesis} for more details on filling curves.

\subsection{Curves}\label{subsec:curves}
A \emph{closed curve} is a free homotopy class of loops on $\Sigma$. It is \emph{essential} if it is neither trivial nor homotopic into a puncture, and \emph{primitive} if it is not a proper power. Two closed curves have the same \emph{type} if they lie in the same $\MCG(\Sigma)$-orbit. We assume throughout that curves are in general position, that is, all their intersections are transverse double points. The \emph{self-intersection number} $i(\gamma,\gamma)$ of a closed curve $\gamma$ is the smallest number of self-intersections of a loop in the class $\gamma$, and the \emph{intersection number} $i(\alpha,\gamma)$ of two closed curves is the smallest number of intersections of two loops in the classes $\alpha$ and $\gamma$. For every hyperbolic metric, the closed geodesic of an essential primitive closed curve $\gamma$ has exactly $i(\gamma,\gamma)$ self-intersections~\cite{degraaf1997making,freedman1982closed}, and by~\cite[Theorem~6]{degraaf1997making},
\begin{equation}\label{eq:powers}
i(\gamma^n,\gamma^n)=n^2\,i(\gamma,\gamma)+n-1\qquad(n\geq1).
\end{equation}

\begin{figure}
\centering
\includegraphics[trim={2cm 3cm 2cm 3cm}, clip, width=0.6\linewidth]{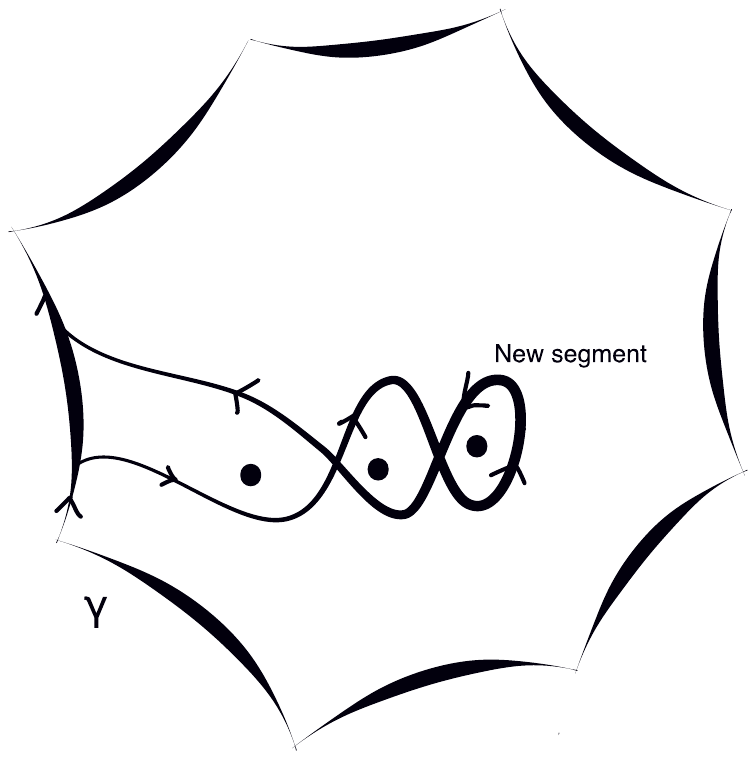}
\caption{A filling curve on a punctured surface. Each puncture lies in a once-punctured disc of the complement.}
\label{fig:filling}
\end{figure}

An essential closed curve is \emph{filling} if the complementary regions of its closed geodesic, for a hyperbolic metric on $\Sigma$, are discs and once-punctured discs. This does not depend on the metric. Equivalently, the curve meets every essential simple closed curve. In particular each puncture lies in a once-punctured disc of the complement (Figure~\ref{fig:filling}), and a filling curve is not simple.

\subsection{Inf invariants and designer metrics}\label{subsec:inf}
Let $\Teich(\Sigma)$ be the Teichm\"uller space of complete hyperbolic metrics of finite area on $\Sigma$. For an essential closed curve $\gamma$ and $X\in\Teich(\Sigma)$, $\ell_\gamma(X)$ is the length of the closed geodesic of $X$ in the class $\gamma$. The function $\ell_\gamma$ is continuous, and the \emph{inf invariant} of $\gamma$ is
\[
m_\gamma:=\inf_{X\in\Teich(\Sigma)}\ell_\gamma(X).
\]
It only depends on the type of $\gamma$. The \emph{inf spectrum} of $\Sigma$ is the set of the inf invariants of the types of essential closed curves on $\Sigma$, counted with multiplicity~\cite{basmajian2026inf}.

A non-simple closed geodesic on a hyperbolic surface has length at least $2\arccosh3$, and the figure-8 on the thrice-punctured sphere has this length~\cite{yamada1982marden}. So every filling curve $\gamma$ satisfies, at every point of $\Teich(\Sigma)$,
\begin{equation}\label{eq:nonsimple}
\ell_\gamma\geq m_\gamma\geq2\arccosh3>3.52\qquad\text{and}\qquad\coth\frac{m_\gamma}2\leq\frac3{2\sqrt2}.
\end{equation}

For the uniqueness of optimal metrics we use the convexity of length functions. On punctured surfaces, a convenient form is due to Bestvina, Bromberg, Fujiwara and Souto~\cite{bestvina2013shearing}: in the shearing coordinates of an ideal triangulation, $\Teich(\Sigma)$ is an open convex set, and the length function of every essential closed curve is convex, and strictly convex if the curve meets every arc of the triangulation~\cite[Theorem~1.3]{bestvina2013shearing}. A filling curve meets every arc which joins punctures, so its length function is strictly convex.

\begin{lem}\label{lem:optimal}
An essential closed curve $\gamma$ on $\Sigma$ is filling if and only if $\ell_\gamma$ is a proper function on $\Teich(\Sigma)$. In this case $\ell_\gamma$ attains its minimum $m_\gamma$ at a unique point $X_\gamma$, the \emph{designer metric}, or \emph{optimal metric}, of $\gamma$.
\end{lem}

For closed surfaces, the existence and uniqueness of the optimal metric of a filling curve are proved in~\cite[Lemma~3.1]{basmajian2025}.

\begin{proof}[Proof of Lemma~\ref{lem:optimal}]
Suppose that $\gamma$ is filling, and let $\alpha$ be an essential simple closed curve. For $X\in\Teich(\Sigma)$, the closed geodesic of $\gamma$ cuts the closed geodesic of $\alpha$ into at most $i(\alpha,\gamma)$ arcs, because closed geodesics realize intersection numbers~\cite[Theorem~7]{degraaf1997making}; this applies because $\alpha$ is simple and $\gamma$ is not, so they are not powers of the same closed curve. Each arc is simple and lies in a complementary region of the closed geodesic of $\gamma$, which is a disc or a once-punctured disc. So it is homotopic with fixed endpoints to a path which runs at most once around the boundary of this region. This boundary has length at most $2\ell_\gamma(X)$, so
\[
\ell_\alpha(X)\leq2\,i(\alpha,\gamma)\,\ell_\gamma(X).
\]
Let $\alpha_1,\dots,\alpha_r$ be essential simple closed curves which together fill $\Sigma$. The function $\ell_{\alpha_1}+\dots+\ell_{\alpha_r}$ is proper~\cite[Lemma~3.1 and Section~IV]{kerckhoff1983nielsen}, and it is at most $2\bigl(i(\alpha_1,\gamma)+\dots+i(\alpha_r,\gamma)\bigr)\,\ell_\gamma$. So $\ell_\gamma$ is proper. On the thrice-punctured sphere there is nothing to prove, since $\Teich(\Sigma)$ is a point.

Conversely, if $\gamma$ is disjoint from an essential simple closed curve $\alpha$, then $\ell_\gamma$ is invariant under the Dehn twist about $\alpha$, whose orbits leave every compact subset of $\Teich(\Sigma)$. So $\ell_\gamma$ is not proper.

A continuous proper function attains its minimum, and the minimum point of $\ell_\gamma$ is unique because $\ell_\gamma$ is strictly convex in shearing coordinates.
\end{proof}

\section{The family and the length formula}\label{sec:family}

In this section we define the curves $\gamma_{m,n}$, we compute their lengths at every point of $\Teich(\Sigma)$ (Proposition~\ref{prop:length}), and we prove a lower bound for the truncated length (Proposition~\ref{prop:sigma}).

\subsection{The curves \texorpdfstring{$\gamma_{m,n}$}{gamma(m,n)}}\label{subsec:base}
Let $\gamma_0$ be a primitive filling closed curve on $\Sigma$, and let $c:=i(\gamma_0,\gamma_0)$. We fix a metric $X_1\in\Teich(\Sigma)$, and we also write $\gamma_0$ for the closed geodesic of $\gamma_0$ for $X_1$; it has $c$ self-intersections, and $c\geq1$ since a filling curve is not simple. The metric $X_1$ only serves to fix a loop which represents $\gamma_0$: it defines $F$, $q$ and $\eta$ below, and it appears again in the proof of Proposition~\ref{prop:upper}. Fix a puncture of $\Sigma$. Since $\gamma_0$ is filling, this puncture lies in a complementary region $F$ of $\gamma_0$ which is a once-punctured disc (Section~\ref{subsec:curves}).

Fix a point $q$ on the boundary of $F$ through which $\gamma_0$ passes only once, together with a side of $\gamma_0$ at $q$ on which $F$ lies. The side has to be chosen because $F$ may lie on both sides of the same arc of $\gamma_0$. We orient $\gamma_0$ so that the chosen side is on its left at $q$. This is not a restriction, since reversing the orientation of $\gamma_0$ changes neither lengths nor self-intersection numbers.

Let $\eta$ be a loop based at $q$ which leaves $q$ on the left of $\gamma_0$, goes once around the puncture inside $F$, and comes back to $q$ from the left. Up to homotopy with $q$ fixed, the only other such loop is $\eta^{-1}$. We consider $\gamma_0$, traversed once from $q$, and $\eta$ as elements of $\pi_1(\Sigma,q)$, and we write $\alpha\beta$ for $\alpha$ followed by $\beta$.

\begin{definition}\label{def:positive}
The loop $\eta$ is \emph{positive} if it goes counterclockwise around the puncture, that is, with the puncture on its left.
\end{definition}

Since $F$ lies on the left of $\gamma_0$ at $q$, the loop $\eta$ is positive if and only if it goes around the puncture in the direction in which $\gamma_0$ runs along the boundary of $F$ at $q$. Exactly one of $\eta$ and $\eta^{-1}$ is positive, and from now on $\eta$ is the positive one. The choice matters: for the figure-8 on the thrice-punctured sphere, $\gamma_0\eta^{-1}$ is homotopic into a puncture.

\begin{definition}\label{def:family}
For $m,n\geq1$, $\gamma_{m,n}$ is the closed curve represented by $\gamma_0^n\eta^m\in\pi_1(\Sigma,q)$.
\end{definition}

\begin{figure}
\centering
\includegraphics[scale=0.1]{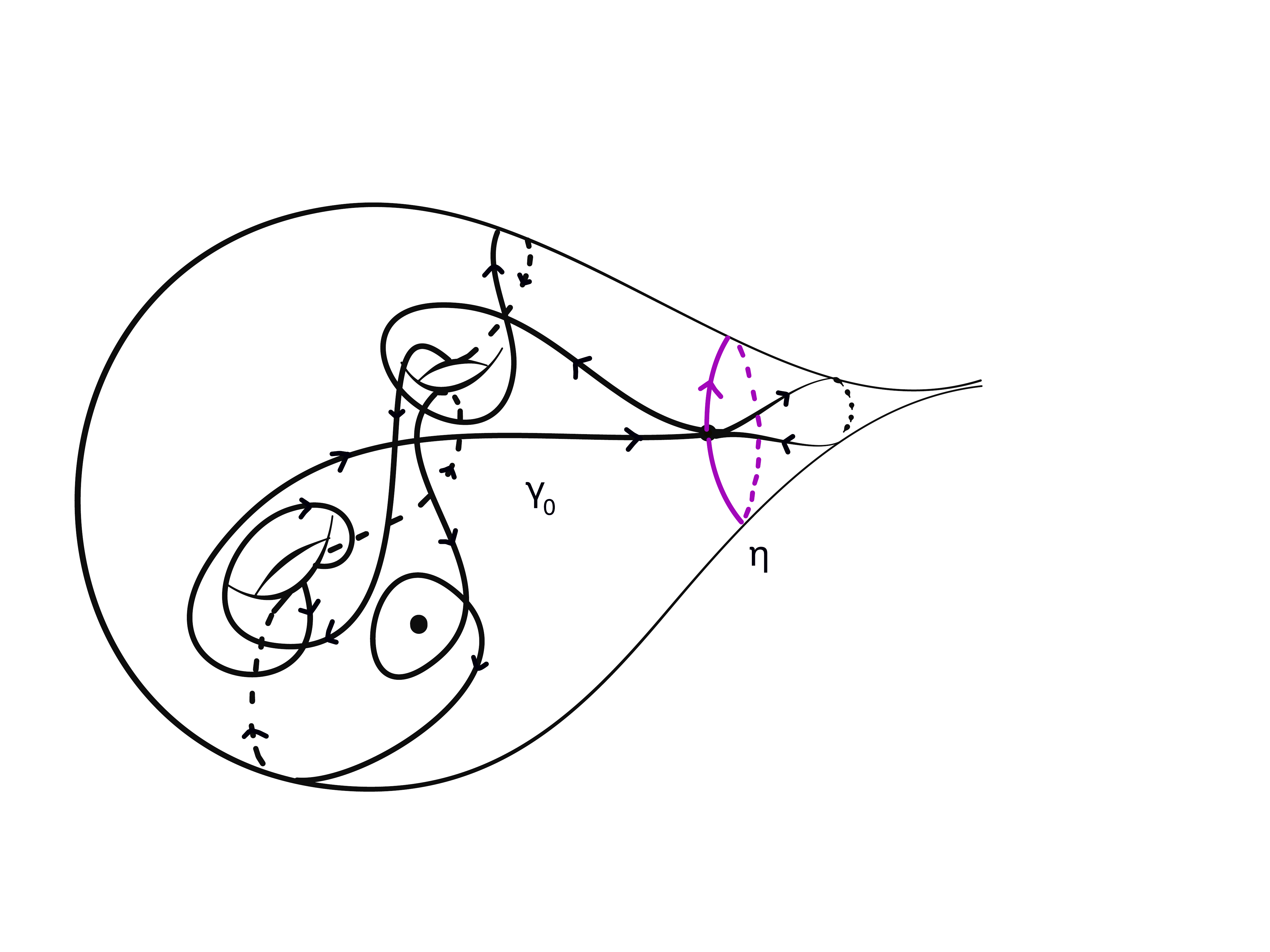}\qquad
\includegraphics[scale=0.1]{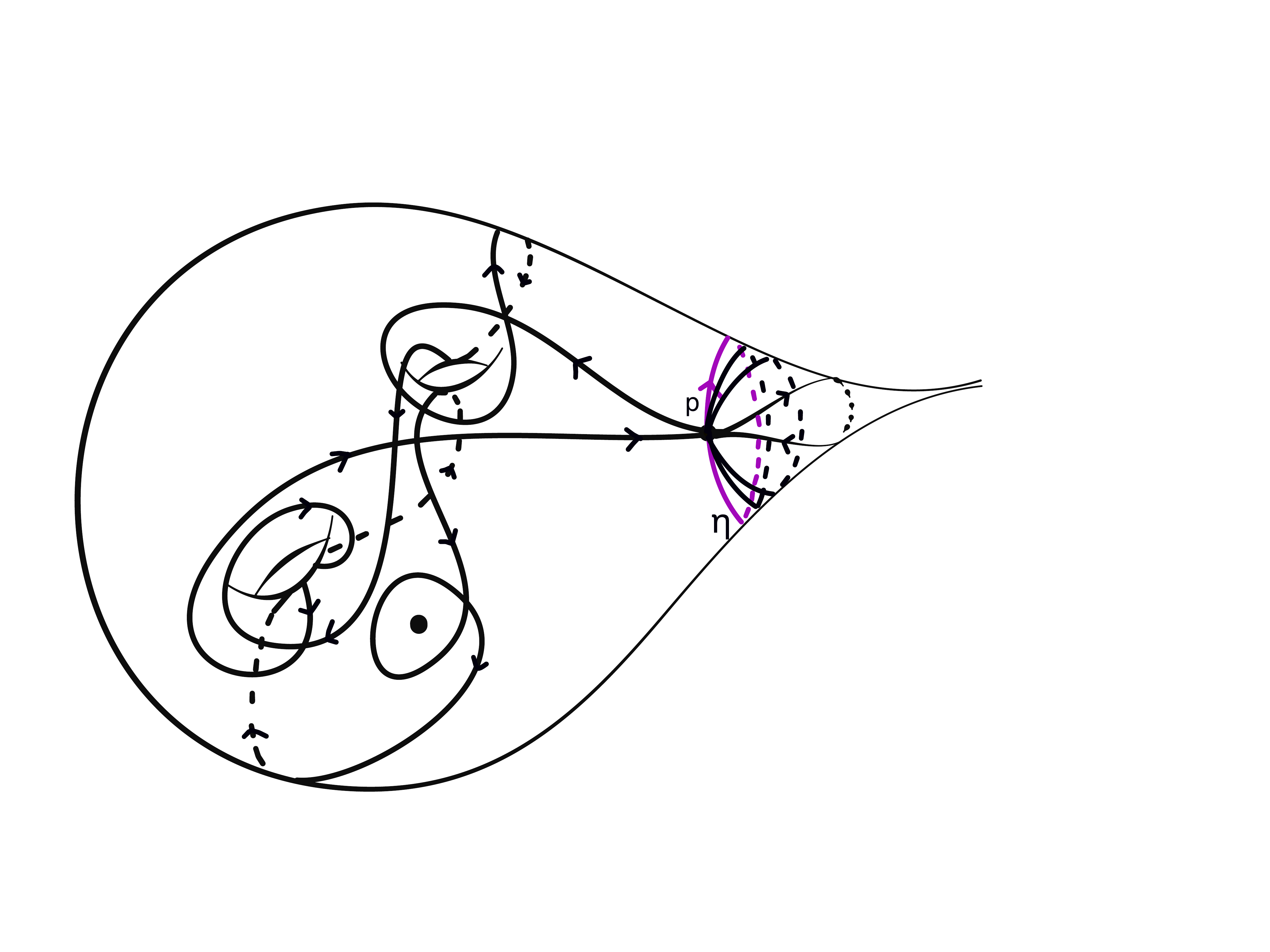}
\caption{Left: a filling curve $\gamma_0$, the once-punctured disc $F$, the point $q$ on its boundary and the positive loop $\eta$. Right: the curve $\gamma_{2,1}$.}
\label{fig:family}
\end{figure}

So $\gamma_{m,n}$ runs $n$ times along $\gamma_0$, then winds $m$ times around the puncture (Figure~\ref{fig:family}). Running $n$ times along $\gamma_0$ multiplies the length by about $n$ and the self-intersection number by about $n^2$. Winding $m$ times around the puncture adds $m$ self-intersections, but only about $2\log m$ to the length. So the family contains many curves with the same self-intersection number and very different lengths.

Throughout, $O(\cdot)$ denotes a bound with a constant which only depends on $\gamma_0$ and $\eta$.

\subsection{Holonomy}\label{subsec:holonomy}
Fix $X\in\Teich(\Sigma)$ and a holonomy group $\Gamma\subset\PSL$ of $X$, acting on the upper half-plane $\HH$; we identify the universal cover of $\Sigma$ with $\HH$ so that the covering map preserves orientation. Fix a lift $\tilde q$ of $q$. For $\alpha\in\pi_1(\Sigma,q)$, the \emph{holonomy} of $\alpha$ is the element of $\Gamma$ which sends $\tilde q$ to the endpoint of the lift of $\alpha$ starting at $\tilde q$. With this convention, the holonomy of a product $\alpha\beta$ is the product of the holonomies of $\alpha$ and $\beta$, in this order. A closed loop which has a lift from a point $z$ to $\psi z$, with $\psi\in\Gamma$, is in the free homotopy class which corresponds to the conjugacy class of $\psi$.

After a conjugation, the holonomy of $\eta$ fixes $\infty$. It generates the stabilizer of $\infty$ in $\Gamma$, which consists of parabolic elements, and it is represented by a matrix
\[
P=\begin{pmatrix}1&t\\0&1\end{pmatrix}.
\]
Here $t>0$, because $\eta$ goes counterclockwise around the puncture: a horocycle around the puncture, traversed counterclockwise, lifts to a horizontal line which has the cusp $\infty$ on its left, so it is traversed to the right. Let
\[
h=\begin{pmatrix}h_{11}&h_{12}\\h_{21}&h_{22}\end{pmatrix}
\]
be the lift to $\SL$ of the holonomy of $\gamma_0$ with positive trace. Its trace is $2\cosh(\ell_{\gamma_0}(X)/2)$. Since $h$ is hyperbolic, it is not in the stabilizer of $\infty$, so $h_{21}\neq0$.

We use three elementary facts about matrices in $\SL$. First, $P^jg$ is obtained from $g$ by adding $jt$ times the second row to the first, so
\begin{equation}\label{eq:affine}
\tr(P^jg)=\tr g+j\,t\,g_{21}\qquad(g\in\SL,\ j\in\mathbb{Z}).
\end{equation}
Second, let $g\in\SL$ with $\tr g>2$ and $g_{21}\neq0$. Its attracting and repelling fixed points $x_+$ and $x_-$ are real, and
\begin{equation}\label{eq:axis}
x_+-x_-=\frac{\sqrt{(\tr g)^2-4}}{g_{21}}.
\end{equation}
So, if $g_{21}>0$, the axis of $g$ is a semicircle of Euclidean diameter $\sqrt{(\tr g)^2-4}/g_{21}$, which $g$ translates from left to right. Third, since the eigenvalues of $h$ are $e^{\pm\ell_{\gamma_0}/2}$, the Cayley--Hamilton theorem gives, for every $n\geq1$,
\begin{equation}\label{eq:hn}
\tr(h^n)=2\cosh\frac{n\ell_{\gamma_0}}{2}\qquad\text{and}\qquad(h^n)_{21}=\frac{\sinh(n\ell_{\gamma_0}/2)}{\sinh(\ell_{\gamma_0}/2)}\,h_{21}.
\end{equation}

\begin{lem}\label{lem:sign}
At every point of $\Teich(\Sigma)$, $h_{21}>0$.
\end{lem}

\begin{proof}[Proof of Lemma~\ref{lem:sign}]
Let $\tilde\gamma_0$ be the lift of the loop $\gamma_0$ through $\tilde q$. It is a line in $\HH$ which is invariant under $h$, it joins the two fixed points of $h$, and $h$ moves its points in the direction of $\gamma_0$, towards the attracting fixed point. Let $\tilde F$ be the lift of $F$ which is on the left of $\tilde\gamma_0$ at $\tilde q$.

The loop $\eta$ leaves $q$ on the left of $\gamma_0$, stays in $F$ and comes back to $q$ from the left. So its lift from $\tilde q$ stays in $\tilde F$, and it arrives at $P\tilde q$ through $P\tilde F$. Hence $P\tilde F=\tilde F$. Since $\eta$ goes once around the puncture, $\tilde F$ contains a half-plane $\{\im z>y\}$, which is the lift of a neighbourhood of the puncture. Since $\tilde F$ is connected and disjoint from $\tilde\gamma_0$, it lies on the side of $\tilde\gamma_0$ which contains this half-plane. So the left side of $\tilde\gamma_0$ is its unbounded side, which means that $\tilde\gamma_0$ runs from its left endpoint to its right endpoint. Hence the attracting fixed point of $h$ is on the right of the repelling one, and $h_{21}>0$ by~\eqref{eq:axis}.
\end{proof}

By~\eqref{eq:axis}, \eqref{eq:hn} and Lemma~\ref{lem:sign}, the axis of $h$ is a semicircle, which $h$ translates from left to right, and $(h^n)_{21}>0$ for every $n\geq1$.

\subsection{The truncated length and the length formula}\label{subsec:delta}
The horoball
\[
H:=\{\im z\geq t\}
\]
projects to a neighbourhood $\mathcal C$ of the puncture, bounded by a horocycle of length $1$. Let $g\in\SL$ represent an element of $\Gamma$ which does not fix $\infty$. Then $g(H)$ is a horoball tangent to $\mathbb{R}$, of Euclidean diameter $1/(g_{21}^2t)$, and $t\,|g_{21}|\geq1$ by Shimizu's lemma~\cite{beardon1983geometry}. So $g(H)$ lies below $H$, the neighbourhood $\mathcal C$ is embedded, and
\begin{equation}\label{eq:shimizu}
d_{\HH}\bigl(H,g(H)\bigr)=2\log\bigl(t\,|g_{21}|\bigr).
\end{equation}

\begin{definition}\label{def:delta}
The \emph{truncated length} of $\gamma_0^n$ at the puncture is
\[
\delta_n(X):=d_{\HH}\bigl(H,h^n(H)\bigr),
\]
and we write $\delta:=\delta_1$.
\end{definition}

\begin{figure}
\centering
\begin{tikzpicture}[scale=1.0]
\draw (-4.2,0) -- (5.6,0);
\node[right] at (5.6,0) {\small $\mathbb{R}$};
\fill[gray!15] (-4.2,3.0) rectangle (5.6,3.7);
\draw (-4.2,3.0) -- (5.6,3.0);
\node at (-3.2,3.35) {\small $H=\{\im z\geq t\}$};
\node[left] at (-4.2,3.0) {\small $t$};
\draw[thick] (2,0) arc (0:180:2);
\draw[thick,->] (0.05,2) -- (0.1,2);
\node[left] at (-1.75,1.3) {\small axis of $h$};
\draw[<->] (-2,-0.35) -- (2,-0.35);
\node[below] at (-1.0,-0.35) {\small $\sigma t$};
\draw[dashed] (5,0) arc (0:180:2);
\node[right] at (4.75,1.3) {\small axis of $PhP^{-1}$};
\draw[<->] (0,-1.0) -- (3,-1.0);
\node[below] at (1.5,-1.0) {\small $t$};
\draw[dotted] (0,0) -- (0,-1.0);
\draw[dotted] (3,0) -- (3,-1.0);
\fill[gray!15] (2.55,0.22) circle (0.22);
\draw (2.55,0.22) circle (0.22);
\node[right] at (2.78,0.3) {\small $h(H)$};
\draw[thick] (2.55,0.44) -- (2.55,3.0);
\node[right] at (2.55,2.4) {\small $\delta$};
\end{tikzpicture}
\caption{The horoball $H$, its image $h(H)$ and their common perpendicular, of length $\delta$. The axis of $h$ has Euclidean diameter $\sigma t$, where $\sigma$ is defined in~\eqref{eq:sigma}, and it crosses its translate by $P^j$ for every integer $j$ with $1\leq j<\sigma$. The figure is not to scale.}
\label{fig:delta}
\end{figure}
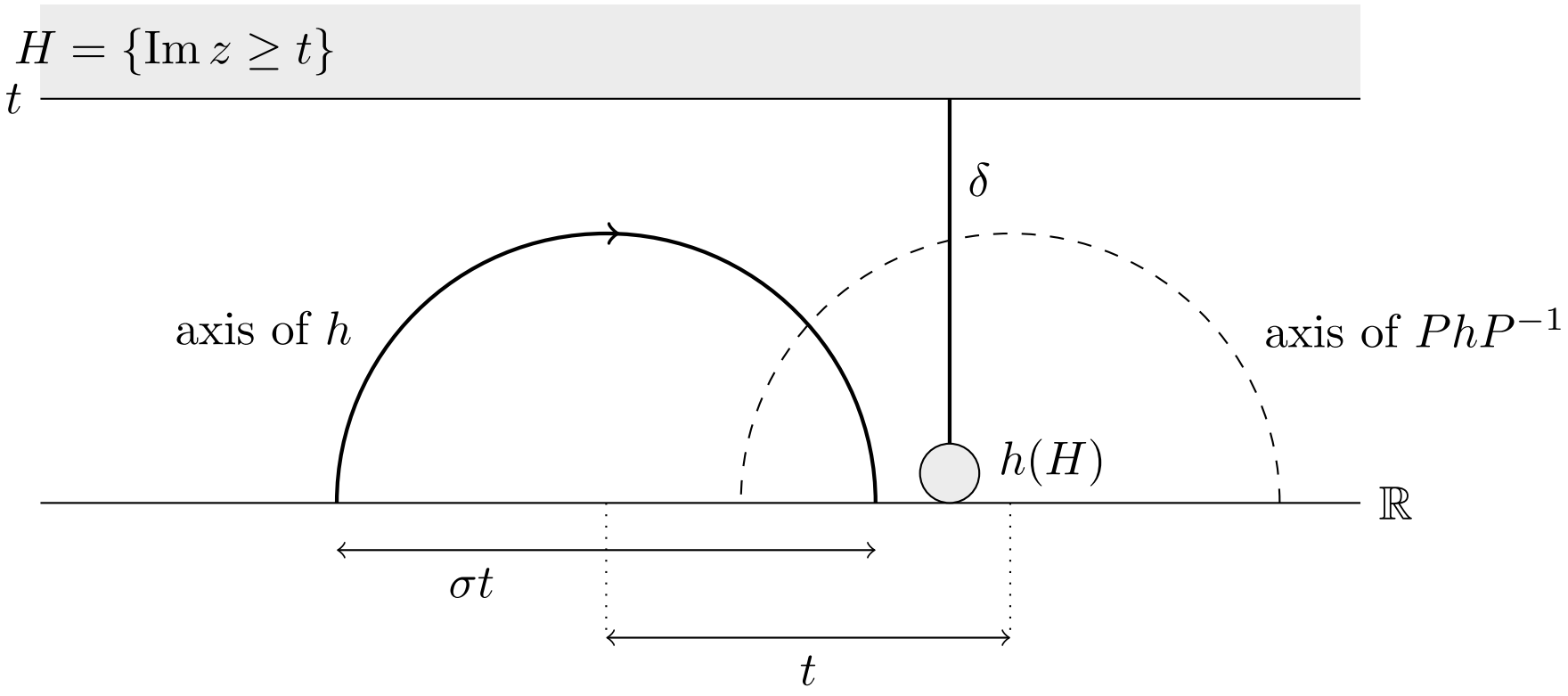

The vertical line through $h^n(\infty)$ is the common perpendicular of $H$ and $h^n(H)$ (Figure~\ref{fig:delta}). It projects to the geodesic which comes from the puncture, follows $\gamma_0$ $n$ times and returns to the puncture: indeed, the path which goes from the puncture to $q$ inside $F$, then $n$ times along $\gamma_0$, and back to the puncture inside $F$ has a lift from $\infty$ to $h^n(\infty)$. So $\delta_n(X)$ is the length of this geodesic between its first and last crossings with the horocycle of length $1$. Up to the factor $\sqrt2$, $e^{\delta_n/2}$ is its $\lambda$-length in the sense of Penner~\cite{penner1987decorated}. By~\eqref{eq:shimizu} and~\eqref{eq:hn},
\begin{equation}\label{eq:deltan}
e^{\delta_n/2}=t\,(h^n)_{21}=e^{\delta/2}\,\frac{\sinh(n\ell_{\gamma_0}/2)}{\sinh(\ell_{\gamma_0}/2)}.
\end{equation}

\begin{prop}\label{prop:length}
For all $X\in\Teich(\Sigma)$ and $m,n\geq1$, with $\ell=\ell_{\gamma_0}(X)$ and $\delta=\delta(X)$,
\[
\cosh\frac{\ell_{\gamma_{m,n}}(X)}{2}=\cosh\frac{n\ell}{2}+\frac m2\,e^{\delta/2}\,\frac{\sinh(n\ell/2)}{\sinh(\ell/2)}.
\]
\end{prop}

\begin{proof}[Proof of Proposition~\ref{prop:length}]
The holonomy of $\gamma_0^n\eta^m$ is represented by $h^nP^m$, which is conjugate to $P^mh^n$. By~\eqref{eq:affine}, \eqref{eq:hn} and~\eqref{eq:deltan},
\[
\tr(P^mh^n)=\tr(h^n)+m\,t\,(h^n)_{21}=2\cosh\frac{n\ell}{2}+m\,e^{\delta_n/2}.
\]
This is larger than $2$. So the holonomy of $\gamma_{m,n}$ is hyperbolic, its trace is $2\cosh(\ell_{\gamma_{m,n}}(X)/2)$, and the formula follows from~\eqref{eq:deltan}.
\end{proof}

In terms of the truncated length of $\gamma_0^n$, the length formula reads
\begin{equation}\label{eq:lengthdelta}
2\cosh\frac{\ell_{\gamma_{m,n}}}{2}=2\cosh\frac{n\ell_{\gamma_0}}{2}+m\,e^{\delta_n/2}.
\end{equation}
For $m=n=1$ it gives $e^{\delta/2}=2\cosh(\ell_{\gamma_{1,1}}/2)-2\cosh(\ell_{\gamma_0}/2)$. So $\delta$ is a continuous function on $\Teich(\Sigma)$, and so is $\delta_n$ for every $n$, by~\eqref{eq:deltan}.

\begin{cor}\label{cor:filling}
For all $m,n\geq1$, the curve $\gamma_{m,n}$ is essential and filling, and $\ell_{\gamma_{m,n}}>n\,\ell_{\gamma_0}$ at every point of $\Teich(\Sigma)$.
\end{cor}

\begin{proof}[Proof of Corollary~\ref{cor:filling}]
The holonomy of $\gamma_{m,n}$ is hyperbolic, so $\gamma_{m,n}$ is essential, and $\ell_{\gamma_{m,n}}>n\ell_{\gamma_0}$ by~\eqref{eq:lengthdelta}. Since $\ell_{\gamma_0}$ is proper (Lemma~\ref{lem:optimal}), so is $\ell_{\gamma_{m,n}}$, and $\gamma_{m,n}$ is filling by Lemma~\ref{lem:optimal}.
\end{proof}

\subsection{A bound on the truncated length}\label{subsec:sigma}
It is convenient to put
\begin{equation}\label{eq:sigma}
\sigma:=2\sinh\frac{\ell_{\gamma_0}}{2}\,e^{-\delta/2}=\frac{2\sinh(\ell_{\gamma_0}/2)}{t\,h_{21}}.
\end{equation}
This is a continuous positive function on $\Teich(\Sigma)$. By~\eqref{eq:deltan} we have $e^{\delta_n/2}=2\sinh(n\ell_{\gamma_0}/2)/\sigma$, and the length formula reads
\begin{equation}\label{eq:lengthsigma}
\cosh\frac{\ell_{\gamma_{m,n}}}{2}=\cosh\frac{n\ell_{\gamma_0}}{2}+\frac m\sigma\,\sinh\frac{n\ell_{\gamma_0}}{2}.
\end{equation}
By~\eqref{eq:axis}, the axis of $h$ is a semicircle of Euclidean diameter $2\sinh(\ell_{\gamma_0}/2)/h_{21}=\sigma t$ (Figure~\ref{fig:delta}). So $\sigma$ measures how far this lift of the closed geodesic of $\gamma_0$ goes into the cusp. A geodesic which goes far into a cusp winds around it and crosses itself, and $\gamma_0$ has only $c$ self-intersections; this bounds $\sigma$.

\begin{prop}\label{prop:sigma}
At every point of $\Teich(\Sigma)$,
\[
\sigma\leq c+1,\qquad\text{that is,}\qquad e^{\delta/2}\geq\frac{2\sinh(\ell_{\gamma_0}/2)}{c+1}.
\]
In particular $\delta$ and all the functions $\delta_n$ are proper on $\Teich(\Sigma)$.
\end{prop}

\begin{proof}[Proof of Proposition~\ref{prop:sigma}]
Fix $X\in\Teich(\Sigma)$. The axis $\operatorname{Ax}(h)$ of $h$ is a lift of the closed geodesic $\hat\gamma_0$ of $\gamma_0$. It is a semicircle of Euclidean diameter $\sigma t$, centred at a point $x$, which $h$ translates from left to right. Let $j$ be an integer with $1\leq j<\sigma$. The semicircle $P^j\operatorname{Ax}(h)$, centred at $x+jt$, is another lift of $\hat\gamma_0$, and since $jt<\sigma t$, it crosses $\operatorname{Ax}(h)$ at the point above $x+jt/2$. There, $\operatorname{Ax}(h)$ goes down and $P^j\operatorname{Ax}(h)$ goes up, and the counterclockwise angle from the direction of $\operatorname{Ax}(h)$ to that of $P^j\operatorname{Ax}(h)$ is
\[
\theta_j=2\arcsin\frac j\sigma\in(0,\pi).
\]
So this point projects to a self-intersection of $\hat\gamma_0$ at which the two branches make the angle $\theta_j$. Here the angle of two branches which cross is the counterclockwise angle from one to the other which lies in $(0,\pi)$; it does not depend on their order, and the covering map preserves it. The angles $\theta_j$ are pairwise distinct, so different values of $j$ give different self-intersections.

Since $\gamma_0$ is primitive, $\hat\gamma_0$ has exactly $c$ self-intersections (Section~\ref{subsec:curves}). So there are at most $c$ integers $j$ with $1\leq j<\sigma$, that is, $\sigma\leq c+1$.

By~\eqref{eq:deltan} and~\eqref{eq:sigma},
\[
e^{\delta_n/2}=\frac{2\sinh(n\ell_{\gamma_0}/2)}{\sigma}\geq\frac{2\sinh(n\ell_{\gamma_0}/2)}{c+1}.
\]
Since $\ell_{\gamma_0}$ is proper and $\delta_n$ is continuous, $\delta_n$ is proper.
\end{proof}

\section{Inf invariants and designer metrics}\label{sec:inf}

In this section we prove Theorem~\ref{thm:inf}. Recall that $m_{\gamma_0}$ and $X_{\gamma_0}$ are the inf invariant and the optimal metric of $\gamma_0$, and that $\ell_{\gamma_0}\geq m_{\gamma_0}\geq2\arccosh3$ on $\Teich(\Sigma)$, with equality in the first inequality only at $X_{\gamma_0}$. The function $\sigma=2\sinh(\ell_{\gamma_0}/2)\,e^{-\delta/2}$ is continuous and satisfies $0<\sigma\leq c+1$ (Proposition~\ref{prop:sigma}); we put $\sigma_0:=\sigma(X_{\gamma_0})$. The curve $\gamma_{m,n}$ is filling (Corollary~\ref{cor:filling}), so it has an optimal metric $X_{\gamma_{m,n}}$, and by~\eqref{eq:lengthsigma}, at every point of $\Teich(\Sigma)$,
\begin{equation}\label{eq:lengthrecall}
\cosh\frac{\ell_{\gamma_{m,n}}}{2}=\cosh\frac{n\ell_{\gamma_0}}{2}+\frac m\sigma\,\sinh\frac{n\ell_{\gamma_0}}{2}.
\end{equation}

\subsection{Bounds on the inf invariant}\label{subsec:bounds}
We first write the length formula in a form which is easier to use.

\begin{lem}\label{lem:calculus}
For all $x>\log3$ and $r>0$,
\[
\Bigl|\,2\arccosh\Bigl(\cosh\frac x2+r\sinh\frac x2\Bigr)-x-2\log(1+r)\Bigr|<3e^{-x}.
\]
\end{lem}

\begin{proof}[Proof of Lemma~\ref{lem:calculus}]
Let $\Lambda:=2\arccosh(\cosh(x/2)+r\sinh(x/2))$ and $u:=e^{-x}<1/3$. Then
\[
2\cosh\frac\Lambda2=e^{x/2}(1+r)+e^{-x/2}(1-r).
\]
The second term is less than $u\,e^{x/2}(1+r)$, so $e^{\Lambda/2}<e^{x/2}(1+r)(1+u)$. Moreover $\Lambda>x$, so $e^{-\Lambda/2}<e^{-x/2}$ and
\[
e^{\Lambda/2}=2\cosh\frac\Lambda2-e^{-\Lambda/2}>e^{x/2}(1+r-ru)>e^{x/2}(1+r)(1-u).
\]
So $\Lambda-x-2\log(1+r)$ lies between $2\log(1-u)$ and $2\log(1+u)$, and both have absolute value at most $-2\log(1-u)\leq2u/(1-u)<3u$.
\end{proof}

Since $n\ell_{\gamma_0}\geq2\arccosh3>\log3$, Lemma~\ref{lem:calculus} with $x=n\ell_{\gamma_0}$ and $r=m/\sigma$ and the length formula~\eqref{eq:lengthrecall} give, at every point of $\Teich(\Sigma)$ and for all $m,n\geq1$,
\begin{equation}\label{eq:approx}
\Bigl|\,\ell_{\gamma_{m,n}}-n\ell_{\gamma_0}-2\log\Bigl(1+\frac m\sigma\Bigr)\Bigr|<3e^{-n\ell_{\gamma_0}}\leq3e^{-n\,m_{\gamma_0}}<0.09,
\end{equation}
where the last inequality holds because $m_{\gamma_0}>3.52$.

\begin{prop}\label{prop:bounds}
For all $m,n\geq1$,
\[
n\,m_{\gamma_0}+2\log\Bigl(1+\frac m{c+1}\Bigr)-0.09\;<\;m_{\gamma_{m,n}}\;<\;n\,m_{\gamma_0}+2\log\Bigl(1+\frac m{\sigma_0}\Bigr)+0.09.
\]
\end{prop}

\begin{proof}[Proof of Proposition~\ref{prop:bounds}]
For the upper bound we apply~\eqref{eq:approx} at $X_{\gamma_0}$, where $\ell_{\gamma_0}=m_{\gamma_0}$ and $\sigma=\sigma_0$, and we use $m_{\gamma_{m,n}}\leq\ell_{\gamma_{m,n}}(X_{\gamma_0})$. For the lower bound we apply~\eqref{eq:approx} at $X_{\gamma_{m,n}}$, where $\ell_{\gamma_{m,n}}=m_{\gamma_{m,n}}$, and we use $\ell_{\gamma_0}\geq m_{\gamma_0}$ and $\sigma\leq c+1$.
\end{proof}

\subsection{Designer metrics}\label{subsec:metrics}
The next proposition controls the optimal metrics for all $m$ and $n$, and describes them when $n$ is large.

\begin{prop}\label{prop:largen}
For all $m,n\geq1$,
\begin{equation}\label{eq:optimalbound}
\ell_{\gamma_0}(X_{\gamma_{m,n}})\leq m_{\gamma_0}+\frac2n\log\frac{c+1}{\sigma_0}.
\end{equation}
Consequently the optimal metrics $X_{\gamma_{m,n}}$, $m,n\geq1$, lie in a compact subset of $\Teich(\Sigma)$, and as $n\to\infty$, uniformly in $m$,
\[
X_{\gamma_{m,n}}\longrightarrow X_{\gamma_0}\qquad\text{and}\qquad m_{\gamma_{m,n}}-n\,m_{\gamma_0}-2\log\Bigl(1+\frac m{\sigma_0}\Bigr)\longrightarrow0.
\]
\end{prop}

\begin{proof}[Proof of Proposition~\ref{prop:largen}]
The idea is to compare the length formula at $X_{\gamma_{m,n}}$ and at $X_{\gamma_0}$. The length of $\gamma_{m,n}$ is smaller at $X_{\gamma_{m,n}}$, while the length of $\gamma_0$ is smaller at $X_{\gamma_0}$. So $\sigma$ has to be larger at $X_{\gamma_{m,n}}$, by a factor which grows exponentially with $n\bigl(\ell_{\gamma_0}(X_{\gamma_{m,n}})-m_{\gamma_0}\bigr)$. Since $\sigma\leq c+1$, this forces $\ell_{\gamma_0}(X_{\gamma_{m,n}})$ to be close to $m_{\gamma_0}$ when $n$ is large.

Fix $m,n\geq1$, and write $\ell^*:=\ell_{\gamma_0}(X_{\gamma_{m,n}})$ and $\sigma^*:=\sigma(X_{\gamma_{m,n}})$. Since $m_{\gamma_{m,n}}\leq\ell_{\gamma_{m,n}}(X_{\gamma_0})$, the length formula~\eqref{eq:lengthrecall} at $X_{\gamma_{m,n}}$ and at $X_{\gamma_0}$ gives
\[
\cosh\frac{n\ell^*}{2}+\frac m{\sigma^*}\,\sinh\frac{n\ell^*}{2}\leq\cosh\frac{n\,m_{\gamma_0}}{2}+\frac m{\sigma_0}\,\sinh\frac{n\,m_{\gamma_0}}{2}.
\]
Since $\ell^*\geq m_{\gamma_0}$, the first term on the left is at least the first term on the right, so
\[
\frac{\sigma^*}{\sigma_0}\geq\frac{\sinh(n\ell^*/2)}{\sinh(n\,m_{\gamma_0}/2)}\geq e^{n(\ell^*-m_{\gamma_0})/2}\geq1.
\]
Here we used that $\sinh x/\sinh y\geq e^{x-y}$ for $x\geq y>0$, because $e^{-x}\sinh x$ increases with $x$. Since $\sigma^*\leq c+1$, this gives~\eqref{eq:optimalbound}, and also
\begin{equation}\label{eq:sigmastar}
\sigma_0\leq\sigma(X_{\gamma_{m,n}})\leq c+1.
\end{equation}

By~\eqref{eq:optimalbound}, all the optimal metrics lie in the set where $\ell_{\gamma_0}\leq m_{\gamma_0}+2\log((c+1)/\sigma_0)$, which is compact because $\ell_{\gamma_0}$ is proper. Moreover $\ell_{\gamma_0}(X_{\gamma_{m,n}})\to m_{\gamma_0}$ as $n\to\infty$, uniformly in $m$. Since $\ell_{\gamma_0}$ is proper and $X_{\gamma_0}$ is its only minimum point, the compact sets $\{\ell_{\gamma_0}\leq m_{\gamma_0}+\kappa\}$ decrease to $\{X_{\gamma_0}\}$ as $\kappa\to0$. So $X_{\gamma_{m,n}}\to X_{\gamma_0}$ uniformly in $m$.

Finally, \eqref{eq:approx} at $X_{\gamma_0}$ and at $X_{\gamma_{m,n}}$ gives
\[
n\ell^*+2\log\Bigl(1+\frac m{\sigma^*}\Bigr)-3e^{-n\,m_{\gamma_0}}<m_{\gamma_{m,n}}<n\,m_{\gamma_0}+2\log\Bigl(1+\frac m{\sigma_0}\Bigr)+3e^{-n\,m_{\gamma_0}}.
\]
Since $\ell^*\geq m_{\gamma_0}$ and $1+m/\sigma^*\geq(\sigma_0/\sigma^*)(1+m/\sigma_0)$ by~\eqref{eq:sigmastar}, we obtain
\[
-2\log\frac{\sigma(X_{\gamma_{m,n}})}{\sigma_0}-3e^{-n\,m_{\gamma_0}}<m_{\gamma_{m,n}}-n\,m_{\gamma_0}-2\log\Bigl(1+\frac m{\sigma_0}\Bigr)<3e^{-n\,m_{\gamma_0}}.
\]
Both bounds tend to $0$ as $n\to\infty$, uniformly in $m$, because $\sigma$ is continuous and $X_{\gamma_{m,n}}\to X_{\gamma_0}$ uniformly in $m$.
\end{proof}

When $n$ is fixed and $m$ is large, the inf invariant and the optimal metric of $\gamma_{m,n}$ are governed by the truncated length $\delta_n$ of $\gamma_0^n$ (Definition~\ref{def:delta}). Recall that $\delta_n$ is continuous and proper (Section~\ref{subsec:delta} and Proposition~\ref{prop:sigma}), so it attains its minimum, which we write $\min\delta_n$, and that by~\eqref{eq:lengthdelta}
\begin{equation}\label{eq:deltarecall}
2\cosh\frac{\ell_{\gamma_{m,n}}}{2}=2\cosh\frac{n\ell_{\gamma_0}}{2}+m\,e^{\delta_n/2}.
\end{equation}

\begin{prop}\label{prop:largem}
For all $m,n\geq1$,
\[
0<m_{\gamma_{m,n}}-2\log m-\min\delta_n<\frac{3(c+1)}{\sqrt2\,m}.
\]
Moreover, for every $n\geq1$, the function $\ell_{\gamma_0}$ has a unique minimum point $Y_n$ on the set of minimum points of $\delta_n$, and $X_{\gamma_{m,n}}\to Y_n$ as $m\to\infty$.
\end{prop}

\begin{proof}[Proof of Proposition~\ref{prop:largem}]

When $m$ is large, the length formula~\eqref{eq:deltarecall} is dominated by the term $m\,e^{\delta_n/2}$. So the inf invariant of $\gamma_{m,n}$ is close to $2\log m+\min\delta_n$, and the optimal metric of $\gamma_{m,n}$ is close to the set of minimum points of $\delta_n$. Among these points, the other term $2\cosh(n\ell_{\gamma_0}/2)$ selects the one where $\ell_{\gamma_0}$ is smallest.

Let $E:=e^{\min\delta_n/2}$, and let $W$ be a minimum point of $\delta_n$. By~\eqref{eq:deltarecall}, $2\cosh(m_{\gamma_{m,n}}/2)$ is the minimum over $\Teich(\Sigma)$ of the function
\[
\Phi_m:=2\cosh\frac{n\ell_{\gamma_0}}{2}+m\,e^{\delta_n/2}.
\]
This function is larger than $2+mE$ everywhere, and $\Phi_m(W)=2\cosh(n\ell_{\gamma_0}(W)/2)+mE$. Since $e^{x/2}<2\cosh(x/2)<e^{x/2}+1$ for $x>0$, we get
\[
mE<e^{m_{\gamma_{m,n}}/2}<mE+2\cosh\frac{n\ell_{\gamma_0}(W)}{2}.
\]
The first inequality is the lower bound. For the upper bound, recall that
\[
E=e^{\delta_n(W)/2}=\frac{2\sinh(n\ell_{\gamma_0}(W)/2)}{\sigma(W)}.
\]
With $\log(1+y)\leq y$ we get
\[
m_{\gamma_{m,n}}-2\log m-\min\delta_n<\frac{4}{mE}\cosh\frac{n\ell_{\gamma_0}(W)}{2}=\frac2m\,\sigma(W)\coth\frac{n\ell_{\gamma_0}(W)}{2}\leq\frac{3(c+1)}{\sqrt2\,m},
\]
because $\sigma(W)\leq c+1$ and $\coth(n\ell_{\gamma_0}(W)/2)\leq\coth(m_{\gamma_0}/2)\leq3/(2\sqrt2)$ by~\eqref{eq:nonsimple}.

We now fix $n$ and let $m$ tend to infinity. Since $\Phi_m$ is smallest at $X_{\gamma_{m,n}}$, and since $e^{\delta_n/2}\geq E$ everywhere, comparing $\Phi_m(X_{\gamma_{m,n}})$ with $\Phi_m(W)$ gives
\[
\ell_{\gamma_0}(X_{\gamma_{m,n}})\leq\ell_{\gamma_0}(W)\qquad\text{and}\qquad e^{\delta_n(X_{\gamma_{m,n}})/2}\leq E+\frac2m\cosh\frac{n\ell_{\gamma_0}(W)}{2}.
\]
Let $Z$ be a limit point of the sequence $(X_{\gamma_{m,n}})_{m\geq1}$, which lies in a compact set by Proposition~\ref{prop:largen}. The right-hand side of the last inequality tends to $E$ as $m\to\infty$. So $\delta_n(Z)=\min\delta_n$ and $\ell_{\gamma_0}(Z)\leq\ell_{\gamma_0}(W)$. Since $W$ is an arbitrary minimum point of $\delta_n$, the point $Z$ is a minimum point of $\ell_{\gamma_0}$ on the set $A_n$ of minimum points of $\delta_n$.

It remains to show that $\ell_{\gamma_0}$ has only one minimum point on $A_n$. We use the shearing coordinates of Section~\ref{subsec:inf}. For every $m\geq1$, the function $\ell_{\gamma_{m,n}}$ is convex in these coordinates, and so is
\[
\frac2m\cosh\frac{\ell_{\gamma_{m,n}}}{2}=\frac2m\cosh\frac{n\ell_{\gamma_0}}{2}+e^{\delta_n/2},
\]
because $x\mapsto\cosh(x/2)$ is convex and increasing on $[0,\infty)$. As $m\to\infty$ these functions converge pointwise to $e^{\delta_n/2}$, which is therefore convex. So $A_n$ is a convex set. Since $\ell_{\gamma_0}$ is strictly convex, it has at most one minimum point on $A_n$. So $\ell_{\gamma_0}$ has a unique minimum point $Y_n$ on $A_n$, every limit point of the sequence $(X_{\gamma_{m,n}})_{m\geq1}$ is $Y_n$, and the sequence, which lies in a compact set, converges to $Y_n$.
\end{proof}

We can now prove the main result of this section. Together with Proposition~\ref{prop:selfint}, it gives Theorem~\ref{thmA} of the introduction.

\begin{thm}\label{thm:inf}
Let $m_{\gamma_0}$ and $X_{\gamma_0}$ be the inf invariant and the designer metric of $\gamma_0$.
\begin{enumerate}
\item For all $m,n\geq1$,
\[
m_{\gamma_{m,n}}=n\,m_{\gamma_0}+2\log m+O(1),
\]
where the $O(1)$ only depends on $\gamma_0$ and $\eta$.
\item The designer metrics $X_{\gamma_{m,n}}$, $m,n\geq1$, lie in a compact subset of $\Teich(\Sigma)$. They converge to $X_{\gamma_0}$ as $n\to\infty$, uniformly in $m$, and for every fixed $n$ they converge as $m\to\infty$ to the point $Y_n$ of $\Teich(\Sigma)$ defined in Proposition~\ref{prop:largem}.
\end{enumerate}
\end{thm}

\begin{proof}[Proof of Theorem~\ref{thm:inf}]
Since $1+m/(c+1)>m/(c+1)$ and $1+m/\sigma_0\leq m\,(1+1/\sigma_0)$, Proposition~\ref{prop:bounds} gives
\[
-2\log(c+1)-0.09<m_{\gamma_{m,n}}-n\,m_{\gamma_0}-2\log m<2\log\Bigl(1+\frac1{\sigma_0}\Bigr)+0.09,
\]
which is~(1). Item~(2) follows from Propositions~\ref{prop:largen} and~\ref{prop:largem}.
\end{proof}

\section{Self-intersection numbers}\label{sec:selfint}

In this section we prove that $\gamma_{m,n}$ is primitive and has $cn^2+n-1+m$ self-intersections (Proposition~\ref{prop:selfint}). Recall that $\gamma_{m,n}$ is represented by $\gamma_0^n\eta^m$, where $\gamma_0$ is a primitive filling curve with $c$ self-intersections and $\eta$ is the positive loop around the puncture. The upper bound is given by an explicit loop. For the lower bound we show that, for every hyperbolic metric, the closed geodesic of $\gamma_{m,n}$ has the same shape as this loop: it winds $m$ times around the puncture, and the rest is a loop homotopic to $\gamma_0^n$.

\subsection{Parallel copies of a closed geodesic}\label{subsec:copies}
Fix a hyperbolic metric on $\Sigma$. Let $\alpha$ be an essential primitive closed curve, let $\hat\alpha$ be its closed geodesic, and let $p\geq1$. Draw $p$ parallel copies of $\hat\alpha$, at small distinct distances on its left. Cut them near a point of $\hat\alpha$ which is not a self-intersection, and reconnect them as in Figure~\ref{fig:representative}: each copy is connected to the next one, which is closer to $\hat\alpha$, and the closest copy is connected to the farthest one. The result is a single loop $R$, which we call a \emph{$p$-fold copy} of $\hat\alpha$; for $p=1$ it is a parallel copy of $\hat\alpha$. It runs $p$ times along $\hat\alpha$, so it is in the class of $\alpha^p$.

Near each self-intersection of $\hat\alpha$, each of the $p$ strands of $R$ along one branch crosses each of the $p$ strands along the other branch once. Where the strands are reconnected, the strand which goes from the closest level to the farthest one crosses each of the $p-1$ others once. There are no other self-intersections. Since $\hat\alpha$ has $i(\alpha,\alpha)$ self-intersections, $R$ has
\[
p^2i(\alpha,\alpha)+p-1=i(\alpha^p,\alpha^p)
\]
self-intersections, by~\eqref{eq:powers}. So $R$ has the smallest number of self-intersections in its class.

\subsection{The upper bound}
Recall that $\gamma_0$ also denotes the closed geodesic of $\gamma_0$ for the metric $X_1$ of Section~\ref{subsec:base}, that the once-punctured disc $F$ lies on its left at the point $q$, and that the positive loop $\eta$ goes counterclockwise around the puncture.

\begin{prop}\label{prop:upper}
For all $m,n\geq1$, $\;i(\gamma_{m,n},\gamma_{m,n})\leq cn^2+n-1+m$.
\end{prop}

\begin{figure}
\centering
\begin{tikzpicture}[scale=0.9, >=stealth]
\draw[dotted] (-3.2,-0.45) -- (5.2,-0.45);
\node[right] at (5.2,-0.45) {\small $\gamma_0$};
\foreach \y in {0,0.5,1.0} {\draw[thick] (-3.2,\y) -- (-1.5,\y);}
\draw[dashed] (-1.5,-0.3) rectangle (0.5,1.3);
\node[below] at (-0.5,-0.5) {\small reconnection};
\draw[thick] (-1.5,1.0) .. controls (-0.7,1.0) and (-0.5,0.5) .. (0.5,0.5);
\draw[thick] (-1.5,0.5) .. controls (-0.7,0.5) and (-0.5,0) .. (0.5,0);
\draw[thick] (-1.5,0) .. controls (-1.1,0) and (-0.9,0.8) .. (-0.2,0.98) .. controls (0.1,1.0) and (0.3,1.0) .. (0.5,1.0);
\draw[thick,->] (0.5,0) -- (5.2,0);
\draw[thick,->] (0.5,0.5) -- (5.2,0.5);
\draw[thick,->] (0.5,1.0) -- (5.2,1.0);
\fill (2.0,2.5) circle (1.6pt);
\draw[thin] (2.0,2.5) -- (0.35,3.6);
\node[left] at (0.35,3.6) {\small puncture};
\draw[thick, domain=0:1, samples=300, variable=\s] plot ({2.0+(1.5-1.0*sin(180*\s))*cos(-90+1080*\s)},{2.5+(1.5-1.0*sin(180*\s))*sin(-90+1080*\s)});
\fill (2.0,1.0) circle (1.6pt);
\node[below] at (2.0,0.98) {\small $q'$};
\node at (4.4,2.6) {\small $F'$};
\end{tikzpicture}
\caption{The loop $R_1$ near $q$, for $n=3$ and $m=3$. In the dashed box the three strands of $R_0$ are reconnected: two of them move one level closer to $\gamma_0$, and the third goes from the closest level to the farthest one and crosses them. The curl is attached at $q'$ and has $m-1$ self-intersections, and $q'$ is one more self-intersection of $R_1$.}
\label{fig:representative}
\end{figure}
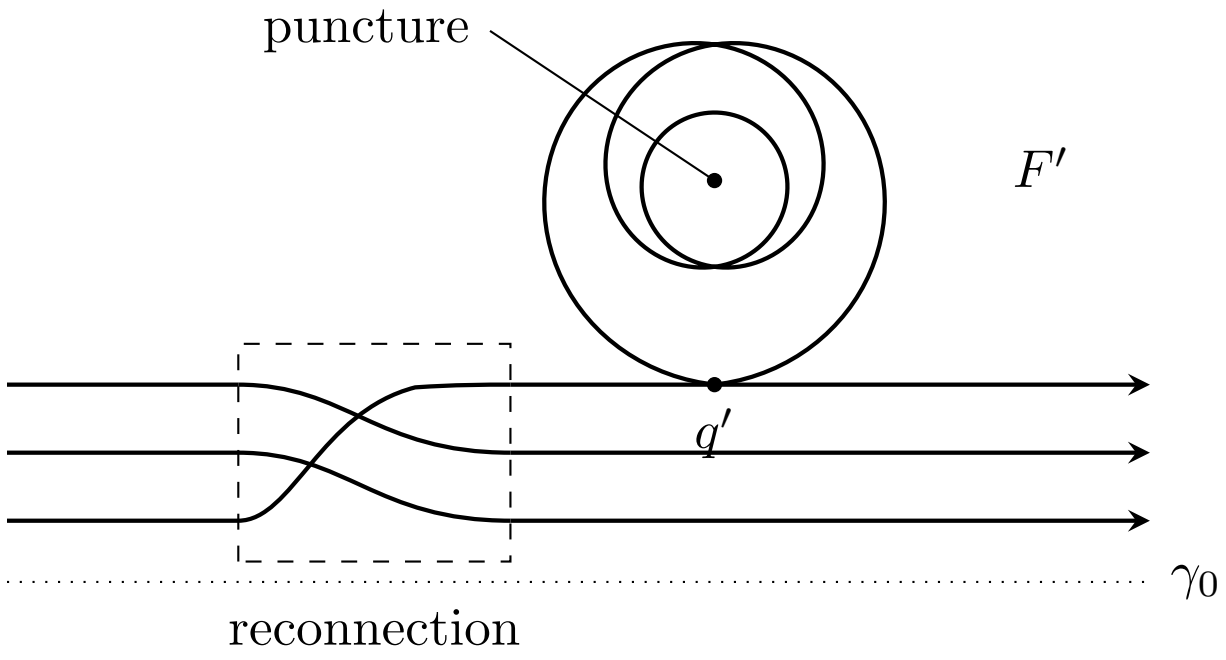

\begin{proof}[Proof of Proposition~\ref{prop:upper}]
Let $R_0$ be an $n$-fold copy of $\gamma_0$, for the metric $X_1$, whose strands are reconnected away from $q$. It is in the class of $\gamma_0^n$, and it has $cn^2+n-1$ self-intersections. Near $q$ its strands lie in $F$, since $F$ is on the left of $\gamma_0$ at $q$. Let $q'$ be the point of the farthest strand which is closest to $q$. The points of $F$ which are farther from $\gamma_0$ than the strands of $R_0$ form a once-punctured disc $F'$, which does not meet $R_0$ and has $q'$ on its boundary.

The \emph{curl} is a loop based at $q'$ which otherwise lies in $F'$, goes $m$ times around the puncture, counterclockwise, and has $m-1$ self-intersections (Figure~\ref{fig:representative}). Let $R_1$ be the loop which runs along $R_0$ from $q'$ back to $q'$, and then along the curl.

Moving the strands of $R_0$ back to $\gamma_0$ moves $q'$ to $q$, deforms $R_0$ into $\gamma_0$ traversed $n$ times, and deforms the curl into a loop based at $q$ which goes $m$ times counterclockwise around the puncture inside $F$. Two loops which leave $q$ on the left of $\gamma_0$, come back to $q$ from the left, otherwise stay in $F$, and wind the same number of times around the puncture, are homotopic with $q$ fixed. So this loop is $\eta^m$, since $\eta$ is positive, and $R_1$ is in the class of $\gamma_0^n\eta^m$, that is, of $\gamma_{m,n}$.

The curl meets $R_0$ only at $q'$, and $R_1$ passes through $q'$ twice: when it enters the curl, and when it leaves it. So the self-intersections of $R_1$ are those of $R_0$, those of the curl, and $q'$. Their number is $cn^2+n-1+m$, which gives the bound.
\end{proof}

Unlike in~\cite[Proposition~4.1(1)]{basmajian2025}, there is no term in $mn$, because the curl does not cross the strands of $R_0$.

\subsection{The axis near the cusp}\label{subsec:axisg}
\begin{figure}
\centering
\begin{tikzpicture}[scale=0.7]
\draw (-5.4,0) -- (11.5,0) node[right] {\small $\mathbb{R}$};
\draw[dotted] (-5.4,2.2) -- (11.5,2.2) node[right] {\small $\im z=t$};
\foreach \j in {1,2,3} {\draw[dashed] ({-4.4+2.2*\j},0) arc (180:0:4.4);}
\draw[very thick,->] (-4.4,0) arc (180:128:4.4);
\draw[very thick] (-2.709,3.467) arc (128:0:4.4);
\draw[line width=3.5pt,gray!60] ({4.4*cos(98)},{4.4*sin(98)}) arc (98:82:4.4);
\node at (-4.85,1.1) {\small $\tilde\gamma$};
\node at (5.45,1.25) {\small $P\tilde\gamma$};
\node at (7.75,1.25) {\small $P^2\tilde\gamma$};
\node at (9.95,1.25) {\small $P^3\tilde\gamma$};
\foreach \j/\y in {1/4.260,2/3.811,3/2.910} {
  \fill ({1.1*\j},\y) circle (2pt);
  \fill ({-1.1*\j},\y) circle (2pt);
}
\node[above] at (1.2,4.3) {\small $a_1$};
\node[above right] at (2.15,3.8) {\small $a_2$};
\node[right] at (3.45,2.95) {\small $a_3$};
\node[above] at (-1.35,4.3) {\small $P^{-1}a_1$};
\node[above left] at (-2.15,3.8) {\small $P^{-2}a_2$};
\node[left] at (-3.45,2.95) {\small $P^{-3}a_3$};
\draw[<->] (0,-0.9) -- (2.2,-0.9);
\node[below] at (1.1,-0.9) {\small $t$};
\draw[dotted] (0,0) -- (0,-0.9);
\draw[dotted] (2.2,0) -- (2.2,-0.9);
\node[below left] at (0,-0.02) {\small $x_0$};
\end{tikzpicture}
\caption{The axis $\tilde\gamma$ of $g=P^mh^n$, traversed from left to right, and its translates by $P,\dots,P^m$, here for $m=3$. The arc of $\tilde\gamma$ from $P^{-m}a_m$ to $a_m$ projects to a loop which winds $m$ times around the cusp. In Section~\ref{subsec:lower}, the strands are reconnected near a point of the grey arc.}
\label{fig:axis}
\end{figure}
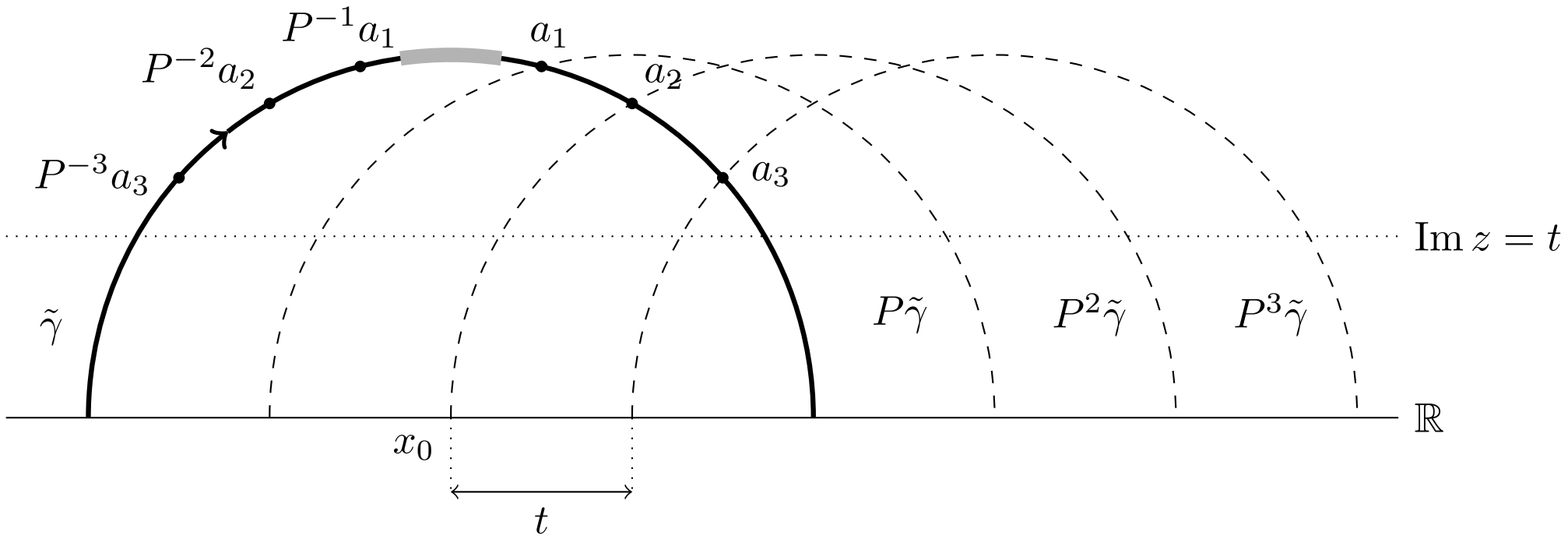

From now on we fix $m,n\geq1$ and $X\in\Teich(\Sigma)$. We use the normalization of Section~\ref{subsec:holonomy}. The holonomy group $\Gamma$ of $X$ acts on the upper half-plane, the puncture corresponds to $\infty$, and the holonomy of $\eta$ is $P(z)=z+t$ with $t>0$. The holonomy of $\gamma_0$ is represented by a matrix $h\in\SL$ with $\tr h=2\cosh(\ell_{\gamma_0}/2)$ and lower left entry $h_{21}>0$ (Lemma~\ref{lem:sign}). Recall that
\[
\sigma=\frac{2\sinh(\ell_{\gamma_0}/2)}{t\,h_{21}}\qquad\text{and}\qquad(h^n)_{21}=\frac{2\sinh(n\ell_{\gamma_0}/2)}{\sigma t}
\]
by~\eqref{eq:sigma} and~\eqref{eq:hn}, and that, by~\eqref{eq:lengthsigma}, the length $\lambda:=\ell_{\gamma_{m,n}}(X)$ of $\gamma_{m,n}$ satisfies
\[
\cosh\frac\lambda2=\cosh\frac{n\ell_{\gamma_0}}2+\frac m\sigma\sinh\frac{n\ell_{\gamma_0}}2.
\]
Here $\ell_{\gamma_0}=\ell_{\gamma_0}(X)\geq2\arccosh3$ by~\eqref{eq:nonsimple}. The holonomy of $\gamma_0^n\eta^m$ is $h^nP^m$, which is conjugate to
\[
g:=P^mh^n.
\]
So the axis $\tilde\gamma$ of $g$ projects to the closed geodesic of $\gamma_{m,n}$, and $g$ translates $\tilde\gamma$ by $\lambda$ (Figure~\ref{fig:axis}).

\begin{lem}\label{lem:axisg}
The axis $\tilde\gamma$ of $g$ is a semicircle, which $g$ translates from left to right. Its Euclidean diameter $D$ satisfies
\begin{equation}\label{eq:D}
\Bigl(\frac Dt\Bigr)^2=m^2+2m\sigma\coth\frac{n\ell_{\gamma_0}}2+\sigma^2,
\end{equation}
so $D>mt$. Let $x_0$ be the centre of $\tilde\gamma$. For $1\leq j\leq m$, the semicircle $P^j\tilde\gamma$ crosses $\tilde\gamma$ at the point $a_j$ above $x_0+jt/2$, and $P^{-j}a_j$ is the point of $\tilde\gamma$ above $x_0-jt/2$. Along $\tilde\gamma$, these points occur in the order
\begin{equation}\label{eq:order}
P^{-m}a_m,\ \dots,\ P^{-1}a_1,\ a_1,\ \dots,\ a_m,
\end{equation}
and the arc of $\tilde\gamma$ from $P^{-m}a_m$ to $a_m$ is shorter than $\lambda$.
\end{lem}

\begin{proof}[Proof of Lemma~\ref{lem:axisg}]
Since $P^mh^n$ is obtained from $h^n$ by adding $mt$ times the second row to the first, $g_{21}=(h^n)_{21}>0$, and $\tr g=2\cosh(\lambda/2)>2$ by Proposition~\ref{prop:length}. By~\eqref{eq:axis}, $\tilde\gamma$ is a semicircle, traversed from left to right, of diameter
\[
D=\frac{\sqrt{(\tr g)^2-4}}{g_{21}}=\frac{2\sinh(\lambda/2)}{g_{21}},\qquad\text{so}\qquad\frac Dt=\frac{\sigma\sinh(\lambda/2)}{\sinh(n\ell_{\gamma_0}/2)}.
\]
By the length formula,
\[
\Bigl(\frac Dt\Bigr)^2=\frac{\sigma^2}{\sinh^2(n\ell_{\gamma_0}/2)}\Bigl(\cosh^2\frac\lambda2-1\Bigr)=\sigma^2+2m\sigma\coth\frac{n\ell_{\gamma_0}}2+m^2.
\]

For $1\leq j\leq m$, the semicircles $\tilde\gamma$ and $P^j\tilde\gamma$ have the same radius $D/2$, and their centres $x_0$ and $x_0+jt$ are at distance $jt<D$. So they cross at the point above $x_0+jt/2$. This gives $a_j$ and $P^{-j}a_j$, and~\eqref{eq:order} holds because $\tilde\gamma$ is traversed from left to right.

On a semicircle of radius $D/2$ centred at $x_0$, the distance from the highest point to the point above $x_0+y$, with $|y|<D/2$, is $\arccosh\bigl(D/\sqrt{D^2-4y^2}\bigr)$. So the arc of $\tilde\gamma$ from $P^{-m}a_m$ to $a_m$ has length $2\arccosh\bigl(D/\sqrt{D^2-m^2t^2}\bigr)$, and by~\eqref{eq:D}
\[
\frac{D^2}{D^2-m^2t^2}=1+\frac{m^2}{2m\sigma\coth(n\ell_{\gamma_0}/2)+\sigma^2}<1+\frac{m^2}{\sigma^2}<\Bigl(1+\frac m\sigma\Bigr)^2.
\]
On the other hand, $\sinh(n\ell_{\gamma_0}/2)>1$ since $\ell_{\gamma_0}\geq2\arccosh3$, so the length formula gives $\cosh(\lambda/2)>1+m/\sigma$. Hence the arc is shorter than $\lambda$.
\end{proof}

The positivity of $\eta$ enters here through $t>0$, which gives the sign of the middle term in~\eqref{eq:D}. For the other orientation, $P$ would be $z\mapsto z-t$, this term would be negative, and $D$ could be smaller than $mt$.

\subsection{The lower bound}\label{subsec:lower}
The curve $\gamma_0$ is primitive by assumption, but $\gamma_{m,n}$ is defined by the word $\gamma_0^n\eta^m$, and we have to prove that it is not a proper power. We do this together with the lower bound. Write $\gamma_{m,n}=\beta^p$, with $\beta$ primitive and $p\geq1$, and let $\hat\beta$ be the closed geodesic of $\beta$ for the metric $X$. The closed geodesic of $\gamma_{m,n}$ is $\hat\beta$ traversed $p$ times, and the axis $\tilde\gamma$ of $g$ is a lift of $\hat\beta$.

Let $R$ be a $p$-fold copy of $\hat\beta$ (Section~\ref{subsec:copies}). We reconnect its strands near a point of $\hat\beta$ which is not a self-intersection and which lifts to a point of $\tilde\gamma$ strictly between $P^{-1}a_1$ and $a_1$, and we take its strands close enough to $\hat\beta$ for Lemma~\ref{lem:split} below to apply. So $R$ is a loop in the class of $\gamma_{m,n}$ with exactly $i(\gamma_{m,n},\gamma_{m,n})$ self-intersections. Since $R$ runs $p$ times along $\hat\beta$, it has a lift $L$ which runs along $\tilde\gamma$, close to it, and which is invariant under $g$. If $z$ is a point of $L$, the arc of $L$ from $z$ to $gz$ runs once along $R$. So every self-intersection of $R$ is the image of exactly two points of this arc, where we take $z$ and not $gz$.

\begin{lem}\label{lem:split}
Suppose that the strands of $R$ are close enough to $\hat\beta$. Then, for $1\leq j\leq m$, the curves $L$ and $P^jL$ cross at a point $z_j$ close to $a_j$, and $P^{-j}z_j$ is a point of $L$ close to $P^{-j}a_j$. Along $L$, these points occur in the order
\begin{equation}\label{eq:params}
P^{-m}z_m,\ \dots,\ P^{-1}z_1,\ z_1,\ \dots,\ z_m,\ gP^{-m}z_m,
\end{equation}
and the arc of $L$ from $z_m$ to $gP^{-m}z_m$ projects to a closed loop $R'$ in the class of $\gamma_0^n$.
\end{lem}

\begin{proof}[Proof of Lemma~\ref{lem:split}]
The point $a_j$ lies on two different lifts of $\hat\beta$, namely $\tilde\gamma$ and $P^j\tilde\gamma$, so it projects to a self-intersection of $\hat\beta$, and so does $P^{-j}a_j$. The strands of $R$ are not reconnected near a self-intersection of $\hat\beta$. So near $a_j$, the curve $L$ runs at a small constant distance from $\tilde\gamma$, and $P^jL$, which is the image of the part of $L$ near $P^{-j}a_j$, runs at a small constant distance from $P^j\tilde\gamma$. Since $\tilde\gamma$ and $P^j\tilde\gamma$ cross transversally at $a_j$, the curves $L$ and $P^jL$ cross at a point $z_j$ close to $a_j$. Then $P^{-j}z_j$ is a point of $L$ close to $P^{-j}a_j$.

By Lemma~\ref{lem:axisg}, the points $P^{-j}a_j$ and $a_j$ occur along $\tilde\gamma$ in the order~\eqref{eq:order}, and $a_m$ comes before $gP^{-m}a_m$, because the arc from $P^{-m}a_m$ to $a_m$ is shorter than $\lambda$. This gives~\eqref{eq:params} when the strands of $R$ are close enough to $\hat\beta$.

The points $z_m$ and $gP^{-m}z_m$ have the same projection to $\Sigma$, so the arc of $L$ between them projects to a closed loop $R'$. Its class corresponds to $gP^{-m}=P^mh^nP^{-m}$, which is conjugate to $h^n$. So it is the class of $\gamma_0^n$.
\end{proof}

We can now state and prove the main result of this section. With Theorem~\ref{thm:inf}, it completes the proof of Theorem~\ref{thmA}.

\begin{prop}\label{prop:selfint}
For all $m,n\geq1$, the curve $\gamma_{m,n}$ is primitive and filling, and
\[
i(\gamma_{m,n},\gamma_{m,n})=cn^2+n-1+m.
\]
\end{prop}

\begin{proof}[Proof of Proposition~\ref{prop:selfint}]
The curve $\gamma_{m,n}$ is filling by Corollary~\ref{cor:filling}. Let $R$, $L$, $z_j$ and $R'$ be as above. By~\eqref{eq:params}, the arc of $L$ from $P^{-m}z_m$ to $gP^{-m}z_m$ consists of the arc $L_1$ from $P^{-m}z_m$ to $z_m$ and of the arc $L_2$ from $z_m$ to $gP^{-m}z_m$, which projects to $R'$. Every self-intersection of $R$ is the image of exactly two points of $L_1\cup L_2$ other than its endpoint $gP^{-m}z_m$. We find three kinds of self-intersections of $R$.

The self-intersections of $R'$ are self-intersections of $R$, and they are images of two points of the interior of $L_2$. Since $R'$ is in the class of $\gamma_0^n$ and $\gamma_0$ is primitive, there are at least $cn^2+n-1$ of them, by~\eqref{eq:powers}.

For $1\leq j\leq m$, the points $P^{-j}z_j$ and $z_j$ of $L_1$ have the same projection to $\Sigma$. This gives $m$ more self-intersections of $R$.

Suppose that $p\geq2$. By the choice of $R$, its strands are reconnected near a point which lifts to a point of $L_1$ strictly between $P^{-1}z_1$ and $z_1$. There, the strand which goes from the closest level to the farthest one crosses all the others, so each strand meets another one. In particular some point of $L_1$ strictly between $P^{-1}z_1$ and $z_1$ projects to a self-intersection of $R$, which is not one of those found above.

So $R$ has at least $cn^2+n-1+m$ self-intersections, and at least one more if $p\geq2$. But $R$ has exactly $i(\gamma_{m,n},\gamma_{m,n})$ self-intersections, and this number is at most $cn^2+n-1+m$ by Proposition~\ref{prop:upper}. Hence $p=1$, which means that $\gamma_{m,n}$ is primitive, and $i(\gamma_{m,n},\gamma_{m,n})=cn^2+n-1+m$.
\end{proof}

\section{Curves with the same self-intersection number}\label{sec:level}

In this section we prove Theorem~\ref{thm:level}. We use the self-intersection numbers computed in Proposition~\ref{prop:selfint}, the results of Section~\ref{sec:inf}, and the approximation~\eqref{eq:approx}: at every point of $\Teich(\Sigma)$,
\[
\Bigl|\,\ell_{\gamma_{m,n}}-n\ell_{\gamma_0}-2\log\Bigl(1+\frac m\sigma\Bigr)\Bigr|<3e^{-n\ell_{\gamma_0}},
\]
where $\ell_{\gamma_0}\geq m_{\gamma_0}\geq2\arccosh3$, and $\sigma$ is a positive function on $\Teich(\Sigma)$ which depends neither on $m$ nor on $n$.

\subsection{Comparing two curves of the family}\label{subsec:compare}
The following lemma compares a curve of the family with one which runs more often along $\gamma_0$ and winds less often around the puncture. We also use it in Section~\ref{sec:gaps}.

\begin{lem}\label{lem:compare}
Let $1\leq n<n'$ and $m\geq m'\geq1$. Then
\[
m_{\gamma_{m',n'}}-m_{\gamma_{m,n}}>(n'-n)\,m_{\gamma_0}-2\log\frac m{m'}-0.1.
\]
\end{lem}

\begin{proof}[Proof of Lemma~\ref{lem:compare}]
Let $X$ be the optimal metric of $\gamma_{m',n'}$, and write $\ell=\ell_{\gamma_0}(X)$ and $\sigma=\sigma(X)$. Then $m_{\gamma_{m',n'}}=\ell_{\gamma_{m',n'}}(X)$ and $m_{\gamma_{m,n}}\leq\ell_{\gamma_{m,n}}(X)$. The approximation~\eqref{eq:approx}, applied to both curves at $X$, gives
\[
m_{\gamma_{m',n'}}-m_{\gamma_{m,n}}>(n'-n)\,\ell-2\log\frac{\sigma+m}{\sigma+m'}-3e^{-n\ell}-3e^{-n'\ell}.
\]
Here $\ell\geq m_{\gamma_0}$, and $(\sigma+m)/(\sigma+m')\leq m/m'$ since $m\geq m'$. Finally $3e^{-n\ell}+3e^{-n'\ell}<0.1$, since $\ell>3.52$, $n\geq1$ and $n'\geq2$.
\end{proof}

\subsection{The curves with \texorpdfstring{$k$}{k} self-intersections}\label{subsec:zeta}
Fix $k>c$. By Proposition~\ref{prop:selfint}, the curve $\gamma_{m,n}$ has exactly $k$ self-intersections if and only if $m=w_{k,n}$, where
\[
w_{k,n}:=k-(cn^2+n-1).
\]
The numbers $w_{k,n}$ decrease with $n$, and $w_{k,1}=k-c\geq1$. Let $N(k)$ be the largest integer $n$ with $w_{k,n}\geq1$, and for $1\leq n\leq N(k)$ put
\[
\zeta_{k,n}:=\gamma_{w_{k,n},\,n}.
\]
These are the curves of the family with exactly $k$ self-intersections: $\zeta_{k,n}$ runs $n$ times along $\gamma_0$ and winds $w_{k,n}$ times around the puncture.

\begin{lem}\label{lem:N}
For every $k>c$,
\[
\sqrt{k/c}-1-\frac1{2c}<N(k)<\sqrt{k/c},\qquad w_{k,N(k)}\leq2c\,N(k)+c+1,
\]
and $w_{k,n}<2\,w_{k,n+1}$ for $1\leq n\leq N(k)-2$.
\end{lem}

\begin{proof}[Proof of Lemma~\ref{lem:N}]
Write $N=N(k)$. We have $w_{k,n}-w_{k,n+1}=2cn+c+1$ for all $n$. Since $w_{k,N}\geq1$ and $w_{k,N+1}\leq0$,
\[
cN^2<k\leq c(N+1)^2+N<c\Bigl(N+1+\frac1{2c}\Bigr)^2,
\]
which gives the bounds on $N$. Moreover $w_{k,N}\leq w_{k,N}-w_{k,N+1}=2cN+c+1$. Finally, if $n\leq N-2$, then $w_{k,n+2}\geq1$, so
\[
w_{k,n+1}>w_{k,n+1}-w_{k,n+2}=2c(n+1)+c+1>w_{k,n}-w_{k,n+1}.\qedhere
\]
\end{proof}

We can now prove the main result of this section, which is Theorem~\ref{thmB} of the introduction.

\begin{thm}\label{thm:level}
\statementB{the family}
\end{thm}

\begin{proof}[Proof of Theorem~\ref{thm:level}]
We prove~(1). By Proposition~\ref{prop:largem} with $n=1$ and $m=w_{k,1}=k-c$,
\[
0<m_{\zeta_{k,1}}-2\log(k-c)-\min\delta<\frac{3(c+1)}{\sqrt2\,(k-c)},
\]
where $\min\delta$ is the minimum of the truncated length of $\gamma_0$. So $m_{\zeta_{k,1}}=2\log k+\min\delta+O(1/k)$.

We prove~(2). By Theorem~\ref{thm:inf}(1),
\[
m_{\zeta_{k,N(k)}}=N(k)\,m_{\gamma_0}+2\log w_{k,N(k)}+O(1).
\]
By Lemma~\ref{lem:N}, $N(k)=\sqrt{k/c}+O(1)$ and $1\leq w_{k,N(k)}\leq2c\,N(k)+c+1$, so $\log w_{k,N(k)}=O(\log k)$.

We prove~(3). Let $1\leq n\leq N(k)-2$. Then $w_{k,n}>w_{k,n+1}\geq1$, and $w_{k,n}<2\,w_{k,n+1}$ by Lemma~\ref{lem:N}. So Lemma~\ref{lem:compare}, applied to $\zeta_{k,n}$ and $\zeta_{k,n+1}$, gives
\[
m_{\zeta_{k,n+1}}-m_{\zeta_{k,n}}>m_{\gamma_0}-2\log2-0.1>2.
\]
So the inf invariants of $\zeta_{k,1},\dots,\zeta_{k,N(k)-1}$ increase strictly. By Lemma~\ref{lem:N}, $N(k)-1>\sqrt{k/c}-2-1/(2c)\geq\sqrt{k/c}-5/2$.
\end{proof}

The proof shows that the inf invariants of $\zeta_{k,1},\dots,\zeta_{k,N(k)-1}$ differ pairwise by more than $2$. Choosing $\gamma_0$ with the smallest possible number of self-intersections, we obtain a statement which only depends on $\Sigma$.

\begin{cor}\label{cor:count}
Let $c$ be the smallest self-intersection number of a filling closed curve on $\Sigma$. For every $k>c$, there are more than $\sqrt{k/c}-5/2$ filling closed curves on $\Sigma$ with exactly $k$ self-intersections whose inf invariants are pairwise distinct. In particular, these curves have pairwise different types.
\end{cor}

\begin{proof}[Proof of Corollary~\ref{cor:count}]
Let $\gamma_0$ be a filling closed curve on $\Sigma$ with $c$ self-intersections. It is primitive: if $\gamma_0=\beta^p$ with $\beta$ primitive and $p\geq2$, then $\beta$ is filling, and $i(\gamma_0,\gamma_0)>i(\beta,\beta)$ by~\eqref{eq:powers}, which contradicts the choice of $\gamma_0$. So Theorem~\ref{thm:level}(3) applies to $\gamma_0$, and the curves $\zeta_{k,n}$ are filling by Corollary~\ref{cor:filling}.
\end{proof}

If $\Sigma$ has genus $g$ and $r$ punctures, then $c=2g+r-2$ in Corollary~\ref{cor:count}, except when $\Sigma$ is the once-punctured torus, where $c=2$. Indeed, the closed geodesic of a filling curve with $c$ self-intersections has $c+2-2g$ complementary regions, by Euler's formula, and each puncture lies in a different one, so $c\geq2g+r-2$. Filling curves with $2g+r-2$ self-intersections are constructed in~\cite{mondal2026thesis}.

\begin{rem}\label{rem:last}
The last curve $\zeta_{k,N(k)}$ is not included in Theorem~\ref{thm:level}(3), because it may wind much less often around the puncture than $\zeta_{k,N(k)-1}$, and its inf invariant can be smaller. This happens for instance on the thrice-punctured sphere, when $\gamma_0$ is the figure-8 and $k=42$. Then $\zeta_{42,5}=\gamma_{13,5}$ and $\zeta_{42,6}=\gamma_{1,6}$, and the traces of their holonomies, computed with~\eqref{eq:affine}, are $68554$ and $66922$. Since $\Teich(\Sigma)$ is a point, $m_{\zeta_{42,6}}<m_{\zeta_{42,5}}$.
\end{rem}

\section{Gaps in the inf spectrum}\label{sec:gaps}

In this section we prove Theorem~\ref{thm:gaps}, which is Theorem~\ref{thmC} of the introduction. We first bound the gaps between the inf invariants of the curves $\gamma_{m,n}$ (Propositions~\ref{prop:mstep}, \ref{prop:nstep} and~\ref{prop:gapL}). Recall the length formula~\eqref{eq:lengthsigma}: at every point of $\Teich(\Sigma)$,
\[
\cosh\frac{\ell_{\gamma_{m,n}}}{2}=\cosh\frac{n\ell_{\gamma_0}}{2}+\frac m\sigma\,\sinh\frac{n\ell_{\gamma_0}}{2},
\]
where $\ell_{\gamma_0}\geq m_{\gamma_0}\geq2\arccosh3$ and $0<\sigma\leq c+1$ (Proposition~\ref{prop:sigma}). The right-hand side is an affine function of $m$.

\subsection{Gaps in the family}\label{subsec:gapsfamily}

\begin{prop}\label{prop:mstep}
For all $m,n\geq1$,
\[
\frac{2}{m+1+C_c}<m_{\gamma_{m+1,n}}-m_{\gamma_{m,n}}<\frac2m,\qquad\text{where }C_c:=\frac{3(c+1)}{2\sqrt2}.
\]
\end{prop}

\begin{proof}[Proof of Proposition~\ref{prop:mstep}]
Fix $m,n\geq1$ and $X\in\Teich(\Sigma)$, and write
\[
\tau:=\frac{n\ell_{\gamma_0}(X)}{2},\qquad y_j:=\cosh\tau+\frac j{\sigma(X)}\sinh\tau\quad(j\geq1),
\]
so that $\ell_{\gamma_{j,n}}(X)=2\arccosh y_j$ and $y_{m+1}-y_m=\sinh\tau/\sigma(X)$. The derivative of $\arccosh$ is $y\mapsto1/\sqrt{y^2-1}$, which is decreasing. So
\[
\frac{2\,(y_{m+1}-y_m)}{\sqrt{y_{m+1}^2-1}}<\ell_{\gamma_{m+1,n}}(X)-\ell_{\gamma_{m,n}}(X)<\frac{2\,(y_{m+1}-y_m)}{\sqrt{y_m^2-1}}.
\]
Since $y_m^2-1>(m\sinh\tau/\sigma(X))^2$, the right-hand side is less than $2/m$. Since $\sqrt{y_{m+1}^2-1}<y_{m+1}$, the left-hand side is larger than
\[
\frac{2}{m+1+\sigma(X)\coth\tau}\geq\frac{2}{m+1+C_c},
\]
because $\sigma\leq c+1$ and $\coth\tau\leq\coth(m_{\gamma_0}/2)\leq3/(2\sqrt2)$ by~\eqref{eq:nonsimple}. So at every point of $\Teich(\Sigma)$,
\begin{equation}\label{eq:pointwisegap}
\frac{2}{m+1+C_c}<\ell_{\gamma_{m+1,n}}-\ell_{\gamma_{m,n}}<\frac2m.
\end{equation}
Evaluating $\ell_{\gamma_{m+1,n}}-\ell_{\gamma_{m,n}}$ at the optimal metric of $\gamma_{m+1,n}$ gives a lower bound for $m_{\gamma_{m+1,n}}-m_{\gamma_{m,n}}$, and evaluating it at the optimal metric of $\gamma_{m,n}$ gives an upper bound. So~\eqref{eq:pointwisegap} implies the proposition.
\end{proof}

By the two bounds, $m\,(m_{\gamma_{m+1,n}}-m_{\gamma_{m,n}})\to2$ as $m\to\infty$, so the constant $2$ in the upper bound is optimal. One more turn along $\gamma_0$ has a different effect.

\begin{prop}\label{prop:nstep}
For all $m,n\geq1$,
\[
m_{\gamma_0}-0.1<m_{\gamma_{m,n+1}}-m_{\gamma_{m,n}}<m_{\gamma_0}+\frac2n\log\frac{c+1}{\sigma_0}+0.1,
\]
where $\sigma_0=\sigma(X_{\gamma_0})$, and $m_{\gamma_{m,n+1}}-m_{\gamma_{m,n}}\to m_{\gamma_0}$ as $n\to\infty$, uniformly in $m$. In particular $m_{\gamma_{m,n}}$ increases strictly with $m$ and with $n$.
\end{prop}

\begin{proof}[Proof of Proposition~\ref{prop:nstep}]
The lower bound is Lemma~\ref{lem:compare} with $m'=m$ and $n'=n+1$. For the upper bound, let $X$ be the optimal metric of $\gamma_{m,n}$. Then
\[
m_{\gamma_{m,n+1}}-m_{\gamma_{m,n}}\leq\ell_{\gamma_{m,n+1}}(X)-\ell_{\gamma_{m,n}}(X),
\]
and~\eqref{eq:approx}, applied to both curves at $X$, gives
\[
\ell_{\gamma_{m,n+1}}(X)-\ell_{\gamma_{m,n}}(X)<\ell_{\gamma_0}(X)+3e^{-n\ell_{\gamma_0}(X)}+3e^{-(n+1)\ell_{\gamma_0}(X)}<\ell_{\gamma_0}(X)+0.1.
\]
The upper bound now follows from the bound~\eqref{eq:optimalbound} on $\ell_{\gamma_0}(X)$. The limit follows from Proposition~\ref{prop:largen}, applied to $n$ and to $n+1$. Finally, the lower bounds in Proposition~\ref{prop:mstep} and in this proposition are positive.
\end{proof}

By Proposition~\ref{prop:selfint}, $\gamma_{m,1}$ is a filling curve with $c+m$ self-intersections. So, for every $k\geq c+2$, Proposition~\ref{prop:mstep} with $n=1$ and $m=k-c-1$ gives two filling curves with $k-1$ and $k$ self-intersections whose inf invariants differ by less than $2/(k-c-1)$.

We now write the bounds of Proposition~\ref{prop:mstep} in terms of the inf invariant of $\gamma_{m,n}$ instead of $m$. Recall that $\sigma_0=\sigma(X_{\gamma_0})$ and that, by Proposition~\ref{prop:bounds},
\begin{equation}\label{eq:boundsrecall}
2\log\Bigl(1+\frac m{c+1}\Bigr)-0.09<m_{\gamma_{m,n}}-n\,m_{\gamma_0}<2\log\Bigl(1+\frac m{\sigma_0}\Bigr)+0.09.
\end{equation}

\begin{prop}\label{prop:gapL}
There are constants $C_1,C_2>0$, which only depend on $c$ and $\sigma_0$, such that for all $m,n\geq1$,
\[
C_1\,e^{-(m_{\gamma_{m,n}}-n\,m_{\gamma_0})/2}<m_{\gamma_{m+1,n}}-m_{\gamma_{m,n}}<C_2\,e^{-(m_{\gamma_{m,n}}-n\,m_{\gamma_0})/2}.
\]
\end{prop}

\begin{proof}[Proof of Proposition~\ref{prop:gapL}]
Write $\Delta:=m_{\gamma_{m,n}}-n\,m_{\gamma_0}$. Since $1+m/\sigma_0\leq m\,(1+1/\sigma_0)$ and $e^{0.045}<1.05$, the upper bound in~\eqref{eq:boundsrecall} gives $e^{\Delta/2}<1.05\,m\,(1+1/\sigma_0)$, so
\[
\frac2m<2.1\,\Bigl(1+\frac1{\sigma_0}\Bigr)\,e^{-\Delta/2}.
\]
The lower bound in~\eqref{eq:boundsrecall} gives $m+c+1<1.05\,(c+1)\,e^{\Delta/2}$. Moreover $m+1+C_c<2\,(m+c+1)$, because $C_c<1.07\,(c+1)$ and $c+1\geq2$. So
\[
\frac{2}{m+1+C_c}>\frac1{m+c+1}>\frac{0.95}{c+1}\,e^{-\Delta/2}.
\]
The proposition now follows from Proposition~\ref{prop:mstep}, with $C_1:=0.95/(c+1)$ and $C_2:=2.1\,(1+1/\sigma_0)$.
\end{proof}

\subsection{Upper bounds on the gaps}\label{subsec:gaps}

We can now prove the main result of this section.

\begin{thm}\label{thm:gaps}
\statementC
\end{thm}

\begin{proof}[Proof of Theorem~\ref{thm:gaps}]
We choose $\gamma_0$ and $\eta$ once and for all for $\Sigma$, so that the constants below only depend on $\Sigma$. This is possible because $\Sigma$ carries filling closed curves~\cite{mondal2026thesis}, and one with the smallest number of self-intersections is primitive, as in the proof of Corollary~\ref{cor:count}. We put $\mu_m:=m_{\gamma_{m,1}}$. By Proposition~\ref{prop:mstep} this sequence is increasing, with $\mu_{m+1}-\mu_m<2/m$, and by Theorem~\ref{thm:inf}(1) there is a constant $C'$ with $|\mu_m-2\log m|\leq C'$ for all $m$. Let $L\geq0$. If $L\leq\mu_1$, then $\mu_1$ lies in $[L,L+Ce^{-L/2}]$ as soon as $C\geq\mu_1e^{\mu_1/2}$. Otherwise let $M\geq2$ be the smallest index with $\mu_M\geq L$. Then $L\leq\mu_M\leq2\log M+C'$ gives $M\geq e^{(L-C')/2}$, and
\[
0\leq\mu_M-L<\mu_M-\mu_{M-1}<\frac2{M-1}\leq\frac4M\leq4e^{C'/2}e^{-L/2}.
\]
So the statement holds with $C:=\max\{\mu_1e^{\mu_1/2},\,4e^{C'/2}\}$.
\end{proof}

Theorem~\ref{thm:gaps} bounds the gaps in the inf spectrum of $\Sigma$. Indeed, let $0\leq a<b$ be such that no closed curve on $\Sigma$ has its inf invariant in the interval $(a,b)$. For every $L$ in $(a,b)$, Theorem~\ref{thm:gaps} gives a filling curve with inf invariant in $[L,L+Ce^{-L/2}]$. This inf invariant is at least $b$, so $b\leq L+Ce^{-L/2}$. Letting $L$ tend to $a$, we get
\[
b-a\leq Ce^{-a/2}.
\]

\begin{rem}\label{rem:pants}
The exponent $1/2$ in Theorem~\ref{thm:gaps} cannot be improved in general. On the thrice-punctured sphere $\HH/\langle A,B\rangle$, with $A(z)=z+2$ and $B(z)=z/(2z+1)$, every essential closed curve is filling, and every trace in $\langle A,B\rangle$ is congruent to $2$ modulo $4$, since $A$ and $B$ are congruent to the identity modulo $2$. Since $\tr(A^kB)=4k+2$, the inf invariants of essential closed curves are the numbers $a_k:=2\arccosh(2k+1)$, $k\geq1$. No closed curve has its inf invariant in $(a_k,a_{k+1})$, and $a_{k+1}-a_k>4/(2k+3)\geq2e^{-a_k/2}$.
\end{rem}

\begin{rem}\label{rem:corkscrew}
Differences of the same order already appear between the inf invariants of curves which are not filling. On a closed surface of genus at least $2$, the inf invariant of a closed curve contained in an embedded pair of pants is its length on the ideal pair of pants~\cite[Proposition~7.1(5)]{basmajian2026inf}. For the corkscrew curves $a^kb$, this length is $2\arccosh(2k+1)$, since $\tr(A^kB)=4k+2$ as in Remark~\ref{rem:pants}. For $k\geq2$, these are the inf invariants of the curves $\gamma_{k-1,1}$ of our family when $\Sigma$ is the thrice-punctured sphere and $\gamma_0$ is the figure-8. Proposition~\ref{prop:mstep} shows that differences of order $1/m$ occur between the inf invariants of filling curves on every punctured surface, for any choice of $\gamma_0$ and $\eta$.
\end{rem}

\end{document}